\documentclass[pdflatex,sn-mathphys-num]{sn-jnl}% Math and Physical Sciences Numbered Reference Style
\usepackage{graphicx}%
\usepackage{multirow}%
\usepackage{amsmath,amssymb,amsfonts}%
\usepackage{amsthm}%
\usepackage{mathrsfs}%
\usepackage[title]{appendix}%
\usepackage{xcolor}%
\usepackage{textcomp}%
\usepackage{manyfoot}%
\usepackage{booktabs}%
\usepackage{algorithm}%
\usepackage{algorithmicx}%
\usepackage{algpseudocode}%
\usepackage{listings}%
\usepackage{enumerate}

\theoremstyle{thmstyleone}%
\newtheorem{theorem}{Theorem}[section]%  meant for continuous numbers
\newtheorem{proposition}[theorem]{Proposition}% 
\newtheorem{example}[theorem]{Example}%
\newtheorem{remark}[theorem]{Remark}%

\newtheorem{corollary}[theorem]{Corollary}

\newtheorem{lemma}[theorem]{Lemma}

\begin{document}

\title[Automatic additivity of surjective truncation preservers]{Automatic additivity of surjective truncation preservers}

%%=============================================================%%
%% GivenName	-> \fnm{Joergen W.}
%% Particle	-> \spfx{van der} -> surname prefix
%% FamilyName	-> \sur{Ploeg}
%% Suffix	-> \sfx{IV}
%% \author*[1,2]{\fnm{Joergen W.} \spfx{van der} \sur{Ploeg} 
%%  \sfx{IV}}\email{iauthor@gmail.com}
%%=============================================================%%

\author[1]{\fnm{Gerardo M.} \sur{Escolano}}\email{gemares@ugr.es}%\equalcont{These authors contributed equally to this work.}

\author[2]{\fnm{Lei} \sur{Li}}\email{leilee@nankai.edu.cn}
%\equalcont{These authors contributed equally to this work.}

\author[1,2]{\fnm{Siyu} \sur{Liu}}\email{760659676@qq.com}
%\equalcont{These authors contributed equally to this work.}

\author*[3]{\fnm{Antonio M.} \sur{Peralta}}\email{aperalta@ugr.es}
%\equalcont{These authors contributed equally to this work.}

\affil[1]{\orgdiv{Departamento de An{\'a}lisis Matem{\'a}tico, Facultad de Ciencias}, \orgname{Universidad de Granada}, \orgaddress{%\street{Avda. Fuente Nueva s/n}, 
		\city{Granada}, \postcode{18071}, %\state{State}, 
		\country{Spain}}}

\affil[2]{\orgdiv{School of Mathematical Sciences and LPMC}, \orgname{Nankai University}, \orgaddress{ \city{Tianjin}, \postcode{300071}, %\state{State}, 
		\country{China}}}

\affil*[3]{\orgdiv{Instituto de Matem{\'a}ticas de la Universidad de Granada (IMAG), Departamento de An{\'a}lisis Matem{\'a}tico, Facultad de Ciencias}, \orgname{Universidad de Granada}, \orgaddress{%\street{Avda. Fuente Nueva s/n}, 
		\city{Granada}, \postcode{18071}, %\state{State}, 
		\country{Spain}}}

%%==================================%%
%% Sample for unstructured abstract %%
%%==================================%%

\abstract{\unboldmath If $a$ and $b$ are elements in a JB$^*$-triple $E$, we say that $a$ is a truncation of $b$ \linebreak ($a\precsim_t b$ in short) if $\{a,a,a\} = \{a,b,a\}$. Suppose $E$ and $F$ are atomic JBW$^*$-triples (i.e. $\ell_{\infty}$-sums of Cartan factors) such that $E$ contains no one-dimensional Cartan factors as direct summands. We prove that every surjective mapping $\Delta : E\to F$ preserving truncations in both directions is automatically a real linear isomorphism, and in such a case there e JBW$^*$-triples $E$ and $F$ are isometrically isomorphic as real. The paper also contains new characterizations of linear dependence of non-zero elements in Cartan factors in terms of truncations and a more detailed study of the relation $\precsim_t$. We also characterise non-zero scalar multiples of minimal tripotents in an arbitrary JBW$^*$-triple $E$ as precisely those elements whose upper truncation sets are maximal among the upper truncation sets of single non-zero elements. The results constitute new advances even in the field of C$^*$ algebras.}

%%================================%%

\keywords{Cartan factor, JB$^*$-triple, truncation, (minimal) tripotent, triple isomorphism, Preservers}

\pacs[MSC Classification]{Primary 47B49 Secondary 46C99, 17C65, 47B48, 47C15, 46H40}

\maketitle

\section{Introduction}

Preservers of certain orders between algebraic structures have been intensively studied in recent contributions. The \emph{diamond partial order} originally arises in the setting of matrices and operators (see, for example, \cite{LebtaniPatricioThome2014,Baksalary_1990_matrix}). If $A$ is a C$^*$-algebra, the diamond partial order on $A$ is defined by $a \leq_{\diamond} b$ if $aA \subseteq bA$, $Aa \subseteq Ab$ and $aa^*a = ab^*a$. The relation ``$\leq_{\diamond}$'' is reflexive, anti-symmetric, and transitive on every unital C$^*$-algebra \cite[Proposition 2.3]{BurMarMor2017}. Let $A$ and $B$ be unital $C^*$-algebras with essential socle, and assume that $B$ is prime. Let $T\colon A \to B$ be a surjective linear map and $h = T(\mathbf{1})$. Burgos, M{\'a}rquez-Garc{\'i}a and Morales-Campoy established in \cite[Theorem 3.3]{BurMarMor2017} that the following conditions are equivalent:
\begin{enumerate}[$(1)$]
	\item $a \leq_\diamond b \Leftrightarrow T(a) \leq_\diamond T(b)$, for every $a, b \in A$,
	\item $hh^* = h^*h = \lambda \mathbf{1}$, with $\lambda \in \mathbb{R}^+$, and $T = hS$, where $S\colon A \to B$ is either a $^*$-isomorphism or a $^*$-anti-isomorphism.
\end{enumerate} As a consequence, for the von Neumann factor $B(H)$ of all bounded linear operators on a complex Hilbert space $H$, if $\Phi\colon B(H) \to B(H)$  is a surjective linear map  preserving the diamond partial order in both directions, then there are unitary operators $u, v$ on $H$, and $\lambda \in \mathbb{R}^+$, such that $\Phi$ is either of the form
$$\Phi(a) = \lambda u a v , \quad \text{for all } a \in B(H),$$
or of the form
$$
\Phi(a) = \lambda  u a^t v , \quad \text{for all } a \in B(H),$$ where $a^t$  denotes a generic complex linear transposition on $B(H)$ defined by $a^t = j a^* j$ for a period-$2$ conjugate-linear isometry $j$ on $H$ (see \cite[Corollary 3.4]{BurMarMor2017}). \smallskip

Truncations can be employed to define a relation weaker than the diamond partial order. We say that an element $a$ in a C$^*$-algebra $A$ is a \emph{truncation} of an element $b \in A$ ($a\precsim_t b$ in short) if $a a^* a = a b^* a$. Clearly, $a\leq_{\diamond} b$  implies $a\precsim_t b,$ while the reciprocal implication is, in general, false. For example, the matrices $a=\begin{pmatrix}
	1 & 1 \\
	0& 0
\end{pmatrix}$ and $b=\begin{pmatrix}
	2 & 0 \\
	0& 0
\end{pmatrix}$ satisfy $a\precsim_t b$ and $a\not\leq_{\diamond} b$ in $M_2(\mathbb{C})$.\smallskip

In 2022, Yao and Ji completely characterised all surjective additive maps on ${B}(H)$ preserving the truncation relation in both directions (see \cite{YaoJi_additive_2022}). The study concludes that these surjective preservers of truncations are close to those determined by Burgos, M{\'a}rquez-Garc{\'i}a, and Morales-Campoy for surjective linear preservers of the diamond partial order. Let ${H}$ be a complex Hilbert space with $\dim H \ge 2$, and let $A\colon {B}({H}) \to {B}({H})$ be an additive surjective map. Then $A$ preserves the truncation of operators in both directions (i.e., $a\precsim_t b \iff A(a) \precsim_t A(b)$ for all $a, b \in {B}({H})$) if, and only if, there exist a non-zero scalar $\alpha \in \mathbb{C}$ and operators $u, v$ on ${H}$ which are both unitary or both anti-unitary such that $A$ takes one of the following two forms: $$A(x) = \alpha\ u x v \  (\forall x \in {B}({H})), \ \ \text{or} \ \ A(x) = \alpha\  u x^* v \ (\forall x \in {B}({H})) \ \  \text{\cite[Theorem 2.3]{YaoJi_additive_2022}.}$$ In particular, an additive bijection on $B(H)$ preserving the relation $\precsim_t$ in both directions is automatically linear or conjugate-linear, continuous, preserves the diamond partial order $\leq_{\diamond}$ in both directions, and is a positive scalar multiple of a triple automorphism for the product $\{x,y,z\} = \frac12 (x y^* z+ z y^* x)$.\smallskip

The study of truncation-preservers continues with a contribution by Mao and Ji in which the hypothesis assuming the additivity of the mapping is completely removed (see \cite[Theorem 3.5]{MaoJi_truncations_2024}). More concretely, for each (not necessarily continuous or additive) bijection $\Phi : {B}({H}) \to {B}({H})$ (with dim$(H)\geq 2$) the following statements are equivalent:
\begin{enumerate}[$(a)$]
	\item $\Phi$ preserves truncations of operators in both directions (i.e., $a\precsim_t b$ if and only if $\Phi(a) \precsim_t \Phi(b)$ for all $a, b \in {B}({H})$).
	\item There exist a non-zero scalar $\alpha \in \mathbb{C}$ and operators $u, v$ on ${H}$ which are either both unitary or both anti-unitary such that
	$$\Phi(x) = \alpha u x v, \ \forall x \in {B}({H}), \hbox{ or } \Phi(x) = \alpha u x^* v, \ \forall x \in {B}({H}).$$
\end{enumerate}

In complex analysis, a classic theorem by {\'E}lie Cartan (1935) classifies all finite-dimensional bounded symmetric domains (generalizations of the open unit disk in dimension $\geq 2$) into six irreducible types. The infinite-dimensional setting gave rise to Cartan factors of types 1 to 6, which generalize Cartan's six irreducible bounded symmetric domains (see \cite{Kaup_real_1997,Friedman_book_2005}). The first four types admit concrete realizations as spaces of bounded linear operators, whereas the remaining two are exceptional finite-dimensional factors. The six types can be defined as follows: \begin{enumerate}[(Type $1$)] \item Rectangular operators: spaces ${B}(H, K)$ of bounded linear operators between two complex Hilbert spaces $H$ and $K$.
	\item Skew-symmetric operators: $B(H)_{\text{skew}}=\{a \in {B}(H) \, : \, a = - a^t = -ja^*j\}$ on a complex Hilbert space $H$. 
	\item Symmetric operators: $B(H)_{\text{sym}}=\{a \in {B}(H) \, : \, a =a^t = ja^*j\}$ on a complex Hilbert space $H$.
	\item Spin factors (closed subspaces of ${B}(H)$ closed under adjoints where $x^2 \in \mathbb{C}I$, generalizing Clifford algebras). More concretely, a spin factor is a complex Hilbert space $S$ equipped with a conjugation $x \mapsto \overline{x}$, whose triple product and norm are defined by 
	$ \{x,y,z\} = \langle x|y \rangle z + \langle z|y \rangle x - \langle x|\overline{z} \rangle \overline{y},$ and \linebreak
	$\| x\|^2 = \langle x | x \rangle + \sqrt{\langle x| x \rangle^2 - |\langle x | \overline{x}\rangle^2|},
	$ respectively (cf. \cite[Chapter 3]{Friedman_book_2005}). 
	\item[(Types 5 \& 6)] Exceptional factors: The \emph{Cartan factors of types 5} and \emph{6}, also called \emph{exceptional} Cartan factors, are spaces of matrices over the eight dimensional complex algebra of Cayley numbers; the type 6 consists of all $3\times3$ self-adjoint matrices, and the type 5 is the subtriple consisting of all $1\times 2$ matrices (see \cite{HamKalPer_determinants_2023} for more details).
\end{enumerate}

Every Cartan factor is a $\mathrm{JB}^*$-triple under an appropriate triple product, even though in most cases it is not an operator algebra. In the first three types the triple product is the same employed for C$^*$-algebras $\{a,b,c\} = \frac12 (a b^* c + c b^* a)$. Concrete details and definitions in JB$^*$-triple theory are given in subsection~\ref{sec: definitions_terminology}.\smallskip

Let $a,b$ be two elements in an arbitrary JB$^*$-triple $E$. We say that \emph{$a$ is a truncation of $b$} ($a\precsim_t b$ in short) if $\{a,a,a\} = \{a,b,a\}$. Note that if a C$^*$-algebra is regarded as a JB$^*$-triple, the relation $\precsim_t$ agrees with the usual relation ``being a truncation'' considered above.\smallskip 

The current state of the art provides a complete characterisation of additive truncation preservers between atomic JBW$^*$-triples (see \cite{LiLiuPe_minimal_2025}).

\begin{theorem}\label{t LiLiuPeralta25} Let $E$ and $F$ be two atomic JBW$^*$-triples, represented as $\displaystyle E=\bigoplus_{k\in\Gamma_1}^{\ell_\infty} C_k,$ and  $F=\bigoplus_{j\in\Gamma_2}^{\ell_\infty}\widetilde C_j,
	$ where the $C_k$'s and the $\widetilde C_j$'s are Cartan factors with dim$(C_k)\geq 2$ for all $k$. Let $A:E\to F$ be a surjective additive mapping. Then, the following two conditions are equivalent:
	\begin{enumerate}[$(a)$]
		\item $A$ preserves truncations in both directions.
		\item There exist a bijection $\sigma:\Gamma_1\to\Gamma_2,$ an invertible positive element  $(\gamma_k)_{k\in\Gamma_1}$ in $\ell_{\infty}(\Gamma_1)$, and a family of linear or conjugate-linear isometric triple isomorphisms $
		\Phi_k:C_k\to\widetilde C_{\sigma(k)}$ such that
		$$A(x)=\big(\gamma_k\Phi_k(\pi_k(x))\big)_{k\in\Gamma_1}
		,$$ for every $x\in E$, where $\pi_k$ is the canonical projection of $E$ onto $C_k$.
	\end{enumerate}
\end{theorem} 

Prior to studying maps that preserve truncations directly in the additive setting \cite{LiLiuPe_minimal_2025}, the authors in \cite{GarLiPeSu_trunc_2024} classified arbitrary (non-linear) bijections $\Delta : E \to F$ between atomic JBW$^*$-triples preserving the truncation of triple products in both directions (i.e. $a \precsim_t \{b, c, b\} \iff \Delta(a) \precsim_t \{\Delta(b), \Delta(c), \Delta(b)\}$), proving that if the restriction of $\Delta$ to each one-dimensional Cartan factor of $E$, if any, is continuous, then $\Delta$ is an isometric real-linear triple isomorphism.
\smallskip

The main result in this article proves that if $E$ and $F$ are atomic JBW$^*$-triples such that $E$ contains no one-dimensional Cartan factors as direct summands, then every (not necessarily additive nor continuous) surjective mapping $\Delta : E\to F$ preserving truncations in both directions is automatically a real linear isomorphism, and in such a case the JBW$^*$-triples $E$ and $F$ are isometrically isomorphic as real Banach spaces (see Theorem~\ref{thm automatic additivity of bijective Truncation preserevers} and Corollary~\ref{c automatic real linearity of bijective Truncation preserevers}). Consequently, the conclusion in Theorem ~\ref{t LiLiuPeralta25} also holds when the additive mapping $A:E\to F$ is replaced with a surjective mapping  $\Delta : E\to F$.\smallskip

Surprisingly, the properties of transitivity and anti-symmetry of the relation ``being a truncation of'' have not been studied in the literature. We establish in Section~\ref{sec:the relation being a truncation of} that $\precsim_t$ is anti-symmetric (see Theorem~\ref{t anti-syymmetry in JBstar triples}) but not transitive (cf. Example~\ref{r reflexivity and transitivity but not anti-symmetry}). The result is new even in the case of C$^*$-algebras. A consequence of the fact that $\precsim_t$ is anti-symmetric shows that every (not necessarily linear nor continuous) mapping preserving truncations in both directions between JB$^*$-triples is injective (see Corollary~\ref{c injectivity is automtic for preserevers of trunc in both directions}). Consequently, in the aforementioned result by Mao and Ji \cite[Theorem 3.5]{MaoJi_truncations_2024}, the hypothesis that $\Phi$ is bijective can be replaced by the assumption that $\Phi$ is surjective. \smallskip

Given an element $a$ in a JB$^*$-triple $E$, we write $$\{a\}_{\precsim_t}^{+} =\{x\in E: a\precsim_t x\}, \hbox{ and } \{a\}_{\precsim_t}^{-} =\{x\in E: x\precsim_t a\}.$$ Among the new tools developed by Mao and Ji in \cite{MaoJi_truncations_2024}, we highlight Proposition 2.2, where these authors establish that two distinct non-zero operators $a, b \in {B}({H})$ are linearly dependent if and only if  $\{a\}_{\precsim_t}^{-} \cap \{b\}_{\precsim_t}^{-} = \{0\}$. In Section~\ref{sec: linear dependence}, we extend the study of linear dependence in terms of truncations to the setting of Cartan factors. Briefly speaking, we conclude that, aside from two surprising pathologies affecting three-dimensional spin factors (see Theorem~\ref{spin factor}) and type 3 Cartan factors (see Theorem~\ref{type 3}), the existence of a non-zero common truncation for two distinct non-zero elements $a, b$ in a Cartan factor characterises their linear independence (see Proposition~\ref{prop: characterization_type_i}, Theorem~\ref{type 2}, Corollary~\ref{corollary spin factor}, Theorem~\ref{type 6}, Corollary~\ref{type 5}, and Theorem~\ref{type 3}).\smallskip 

When considering an $\ell_{\infty}$-sum of more than one Cartan factor, non-zero elements $a$ and $b$ lying in two different summands are clearly linearly independent, yet $\{a\}_{\precsim_t}^{-} \cap \{b\}_{\precsim_t}^{-} = \{0\}$. Consequently, the characterisation of linear dependence established above does not extend to general atomic JBW$^*$-triples. To overcome these difficulties, we shift our focus from $\{a\}_{\precsim_t}^{-}$ to $\{a\}_{\precsim_t}^{+}$. Specifically, in Proposition~\ref{linear dependence scalar multiples of minimal tripotents}, we prove that if $E$ is a $\mathrm{JB}^*$-triple and $a, b \in E$ are distinct non-zero scalar multiples of minimal tripotents, then $\{a\}_{\precsim_t}^+ \cap \{b\}_{\precsim_t}^+ = \emptyset$ if and only if $a$ and $b$ are linearly dependent.\smallskip

The results in Section~\ref{sec: characterisation of minimal tripotents} present a new characterisation of scalar multiples of minimal tripotents in JBW$^*$-triples in terms of truncations. Recall that for each element $a$ in a JB$^*$-triple $E$ its inner quadratic annihilator is defined  as $${}^{\perp_q}\{a\} = \{b \in E : \{a, b, a\} = 0\},$$ which is precisely the set of elements $z \in E$ such that $a$ is a truncation of $a + z$, i.e., $\{a\}_{\precsim_t}^+ = a + {}^{\perp_q}\{a\}$. By \cite[Theorem 2.4]{LiLiuPe_minimal_2025}, a non-zero $a\in E$ is a positive multiple of a minimal tripotent precisely when its quadratic annihilator ${}^{\perp_q}\{a\}$ is maximal among those of single non-zero elements. This property is useful for deducing that every surjective additive mapping between $\mathrm{JB}^*$-triples preserving truncations in both directions preserves the set of scalar multiples of minimal tripotents (see \cite[Lemma 4.1]{LiLiuPe_minimal_2025}). However, if the mapping is not assumed to be additive, this characterisation is no longer applicable. To bridge this gap, we establish a new characterisation proving that a non-zero element $a$ in a JBW$^*$-triple $E$ is a positive scalar multiple of a minimal tripotent if and only if $\{a\}_{\precsim_t}^{+}$ is maximal among sets of upper bounds of single non-zero elements for the relation $\precsim_t$ (see Theorem~\ref{t chracterisation of multiples of minimal tripotents}). Here, the assumption that $E$ is a JBW$^*$-triple cannot be relaxed.

\subsection{Definitions and terminology}\label{sec: definitions_terminology}

A \emph{JB$^*$-triple} \cite{Kaup_riemann_1983} is a complex Banach space $E$ that is, in addition, equipped with a
continuous triple product $\{\cdot,\cdot,\cdot\}\colon E^{3}\to E$, linear in the first and third variables and conjugate-linear in the second, and enjoys the following properties: the operators
$L(a,b)\colon c\mapsto\{a,b,c\}$ satisfy the \emph{Jordan identity}
\[
L(w,v)\{x,y,z\} = \{L(w,v)x,y,z\} - \{x,L(v,w)y,z\} + \{x,y,L(w,v)z\},
\] $L(x,x)$ is hermitian with non-negative spectrum, and $\|\{x,x,x\}\|=\|x\|^{3}$ for all $x\in E$. We write $Q(a,b)$ for the conjugate-linear operator
$z\mapsto\{a,z,b\}$, and abbreviate $Q(a):=Q(a,a)$; all these maps are bounded.\smallskip

Each complex subspace $F\subseteq E$ with $\{F,F,F\}\subseteq F$ is called a \emph{subtriple}. A subtriple is a JB$^*$-triple again as soon as it is closed \cite[Proposition 5.3]{Kaup_riemann_1983}. A subspace
$I\subseteq E$ is an \emph{inner ideal} when $\{I,E,I\}\subseteq I$.\smallskip

Every C$^*$-algebra is a JB$^*$-triple for the product
\begin{equation}\label{eq: def_triple_prod_C_ast}
	\{x,y,z\} = \frac{1}{2}(xy^{*}z + zy^{*}x),
\end{equation}
and so is $B(H,K)$ with the same product, even though $B(H,K)$ need not be a C$^*$-subalgebra of any
$B(H)$; these are the \emph{Cartan factors of type 1}. For the next two types, fix a conjugation $j$
of $H$, that is, a conjugate-linear isometry with $j^{2}=\mathrm{id}$; then
$B(H)_{\text{skew}}=\{a\in B(H):a=-ja^{*}j\}$ and $B(H)_{\text{sym}}=\{a\in B(H):a=ja^{*}j\}$ are the
\emph{Cartan factors of types 2 and 3}. A complex Hilbert space $S$ endowed with a conjugation
$x\mapsto\overline{x}$ is a \emph{spin factor} (a Cartan factor of \emph{type 4}) when it carries the
triple product
\[
\{x,y,z\}=\langle x|y\rangle z+\langle z|y\rangle x-\langle x|\overline{z}\rangle\overline{y},
\qquad
\|x\|^{2}=\langle x|x\rangle+\sqrt{\langle x|x\rangle^{2}-|\langle x|\overline{x}\rangle|^{2}},
\]
as in \cite[Chapter 3]{Friedman_book_2005}. The \emph{exceptional} factors, of \emph{types 5 and 6},
are built over the eight-dimensional complex algebra of Cayley numbers: the $1\times2$ matrices, and
the $3\times3$ self-adjoint matrices, respectively (see \cite{HamKalPer_determinants_2023}). Each of
the six types is treated in subsections \ref{subsec:type 1}--\ref{subsec type 3}.\smallskip

Idempotents and projections make no sense in this setting. Instead, their role is taken by the \emph{tripotents}, the elements $e\in E$ with $\{e,e,e\}=e$. In a C$^*$-algebra with the product
\eqref{eq: def_triple_prod_C_ast} the tripotents are exactly the partial isometries.\smallskip

Given a tripotent $e$, put $E_j(e)=\{x\in E: L(e,e)x=\tfrac{j}{2}x\}$ for $j=0,1,2$. These subspaces induce the so-called
\emph{Peirce decomposition} $E=E_0(e)\oplus E_1(e)\oplus E_2(e)$, whose summands are subtriples, and
the associated \emph{Peirce projections} are $$
P_2(e)=Q(e)^{2},\qquad P_1(e)=2L(e,e)-2Q(e)^{2},\qquad
P_0(e)=\mathrm{Id}_{E}-2L(e,e)+Q(e)^{2}.
$$ The Peirce decomposition is governed by the \emph{Peirce rules}:$$ \{E_i(e),E_j(e),E_k(e)\}\subseteq E_{i-j+k}(e),\qquad \{E_0(e),E_2(e),E\}=\{E_2(e),E_0(e),E\}=0,$$ where $E_{l}(e)=0$ for $l\notin\{0,1,2\}$. When equipped with the product $a\circ_{e}b=\{a,e,b\}$ and the
involution $a^{*_{e}}=\{e,a,e\}$, the Peirce $2$-subspace $E_2(e)$ is a unital JB$^*$-algebra with
unit $e$ \cite[Corollary 4.2.30]{CabRodVol1}.\smallskip

We say that a tripotent $e$ is \emph{minimal} if $E_2(e)=\mathbb{C}e$, \emph{complete} if $E_0(e)=\{0\}$, and
\emph{unitary} if $E_2(e)=E$. The sets of all tripotents, of all minimal tripotents and of all
complete tripotents of $E$ are denoted by $\mathcal{U}(E)$, $\mathcal{U}_{\text{min}}(E)$ and
$\mathcal{U}_{\text{max}}(E)$, respectively.\smallskip

Non-trivial tripotents need not exist in a general JB$^*$-triple, with $C_0[0,1]$ serving as a standard counterexample. By contrast, since the extreme points of the closed unit ball coincide with the complete tripotents \cite[Lemma 4.1]{BraKaUp_holomorphic_1978}, any JB$^*$-triple that is also a dual Banach space is richly supplied with them. Known as \emph{JBW$^*$-triples}, these spaces serve as the triple-system counterparts of von Neumann algebras. Every von Neumann algebra is a JBW$^*$-triple for the product \eqref{eq: def_triple_prod_C_ast}. Similarities go further, each JBW$^*$-triple has a unique isometric predual for which the triple product is separately weak$^*$-continuous \cite{BarTi_weak_1986}.\smallskip

Elements $x,y$ in a JB$^*$-triple $E$ satisfying $L(x,y)=0$ are called \emph{orthogonal} ($x\perp y$ in short). This symmetric relation generalizes ordinary C$^*$-algebraic orthogonality, and between two tripotents $e$ and $v$ it holds precisely when $v\in E_0(e)$ (equivalently, $e\in E_0(v)$). It further endows $\mathcal{U}(E)$ with its standard partial order, under which $e\le u$ means that $u-e$ is a tripotent orthogonal to $e$, or equivalently, that $e$ is a projection of the JB$^*$-algebra $E_2(u)$.\smallskip

We call a JBW$^*$-triple $M$ \emph{atomic} if the linear span of its minimal tripotents is weak$^*$-dense in $M$, in which case every non-zero tripotent in $M$ arises as the supremum of a family of mutually orthogonal minimal tripotents \cite[page 200]{Kaup_real_1997}. A prime example is $B(H)$, whose minimal tripotents are the rank-one operators $\xi\otimes\eta$ given by $(\xi\otimes\eta)(\zeta)=\langle\zeta\vert{}\eta\rangle\xi$ for unit vectors $\xi,\eta\in H$. More generally, all Cartan factors are atomic, every atomic JBW$^*$-triple decomposes as an orthogonal $\ell_\infty$-sum of Cartan factors, and every JB$^*$-triple embeds isometrically into an atomic one \cite[Proposition 2 and Theorem E]{FriRuss86GN}.\smallskip

For any element $a$ in a JB$^*$-triple $E$, we associate two canonical tripotents in the bidual $E^{**}$ (or in $E$ itself when $E$ is a JBW$^*$-triple). First, the \emph{range tripotent} $r(a)$ is the smallest tripotent making $a$ a positive element of the JBW$^*$-algebra $E^{**}_2(r(a))$, where it coincides with the range projection of $a$. Crucially, $r(a)$ does not depend on whether it is computed in $E^{**}$ or in the bidual of any JB$^*$-subtriple containing $a$. Second, assuming $\Vert{}a\Vert{}\le 1$, the \emph{support tripotent} $u(a)\in E^{**}$ is the largest tripotent satisfying $Q(u(a))(a)=u(a)$, yielding the chain of inequalities $u(a)\le a\le r(a)$ inside the ordered JBW$^*$-algebra $E^{**}_2(r(a))$ \cite[Lemma 3.3]{EdRut_facial_1988}, \cite[Section 5.10.2]{CabROdvol2}.

\section{The relation ``being a truncation of''}\label{sec:the relation being a truncation of}

This section is devoted to review the definition and the basic properties of the relation ``being a truncation of'' in the general setting of JB$^*$-triples. We also present new properties of this relation. Although the notion of truncation traces back to operators in $B(H)$, the formal definition in the setting of JB$^*$-triples was introduced in \cite{GarLiPeSu_trunc_2024}.\smallskip

Let $a,b$ be two elements in a JB$^*$-triple $E$. Recall that \emph{$a$ is a truncation of $b$} ($a\precsim_t b$ in short) if $\{a,a,a\} = \{a,b,a\}$.\smallskip

Let $e$ and $v$ be tripotents in a JB$^*$-triple $E$. It is known that  $e\precsim_t v$ if and only if $e\leq v$ with respect to the usual partial order on the set of tripotents of $E$, that is, $v-e$ is a tripotent orthogonal to $e$ (see \cite[Corollary 2.5]{GarLiPeSu_trunc_2024}).

\begin{remark}\label{r characterization of being a truncation in terms of q-annihilators}
	It is known from \cite[Lemma 2.4]{GarLiPeSu_trunc_2024} that for elements $a,b$ in a JB$^*$-triple $E,$ we have $a\precsim_t b$ if and only if one of the following equivalent statements holds: 
	\begin{enumerate}[$(a)$]
		\item $b = a + z $ for some $z \in E$ with $\{a,z,a\} = 0$;
		\item $a = P_2(r(a))(b)$ where $r(a)$ is the range tripotent of a in $E^{**}$. 
	\end{enumerate}
\end{remark}

Let $F$ be a JB$^*$-subtriple of a JB$^*$-triple $E$. Suppose $a$ and $b$ are elements in $F$. Obviously, $a\precsim_t b$ in $F$ if and only if $a\precsim_t b$ in $E$. The relation $\precsim_t$ is clearly reflexive, while the next example shows that it is not transitive.

\begin{example}\label{r reflexivity and transitivity but not anti-symmetry} Consider the $C^*$-algebra $M_2(\mathbb{C})$ and the elements$$e = \begin{pmatrix} 1 & 0 \\ 0 & 0 \end{pmatrix}, \quad a = \begin{pmatrix} 1 & 1 \\ 0 & 0 \end{pmatrix}, \quad \text{and} \quad b = \begin{pmatrix} 0 & 2 \\ 0 & 0 \end{pmatrix}.$$It is straightforward to check that $e \precsim_t a$ and $a \precsim_t b$, but $e \not\precsim_t b$.
\end{example}

The anti-symmetry of the relation $\precsim_t$ will require a deeper argument. We begin in the case of C$^*$-algebras. 

\begin{proposition}\label{p anti-syymmetry in Cstar algebras} Let $A$ be a C$^*$-algebra. Then the relation $\precsim_t$ is anti-symmetric on $A$, that is, if $a$ and $b$ are two elements in $A$ such that $a\precsim_t b$ and $b\precsim_t a$, then $a = b.$
\end{proposition}

\begin{proof} Set $c = a - b$. It follows from the assumptions that $$a a^* a= \{a,a,a\} = \{a,b,a\} = a b^* a, \hbox{ and  } b b^* b= \{b,b,b\} = \{b,a,b\} = b a^* b.$$ Therefore $a c^* a = b c^* b =0$. Furthermore, 
	$$ (ac^*)^2 = a c^* a c^* = 0,\hbox{ and } (b c^*)^2 = b c^* b c^* = 0.$$
	
	The element $$d = cc^* = (a-b) c^* = a c^* - b c^*$$ is positive in $A$. It is also easy to check from the above that \begin{equation}\label{eq d^2} \begin{aligned}
			d^2 &= (a c^* - b c^*)^2 = (ac^*)^2 + (b c^*)^2 - a c^* b c^*-  b c^* a c^* \\
			& =  (a c^*) (ac^* -b c^*)+ (ac^*- b c^*) (a c^*) = (a c^*) d+ d (a c^*).
		\end{aligned}
	\end{equation} Consequently, $$ (ac^*) d^2 = (ac^*) d (ac^*) = d^2 (ac^*),$$ which ensures that $d^2$ commutes with $ac^*$. Having in mind that $d$ is positive, we deduce that $d$ also commutes with $ac^*$. We deduce from \eqref{eq d^2} and the last observation that $$d^4 = ((a c^*) d+ d (a c^*))^2 = (2 d (ac^*))^2 = 4 d^2 (ac^*)^2 = 0,$$ which guarantees that $d = c c^* =0$, hence $c= a-b=0$, and therefore $a=b$.
\end{proof}

Our next step covers the case of finite dimensional JB$^*$-triples. 

\begin{proposition}\label{p anti-syymmetry in finite dimensional JBstar triples} Let $E$ be a finite dimensional JB$^*$-triple. Then the relation $\precsim_t$ is anti-symmetric on $E$.
\end{proposition}

\begin{proof} We begin by observing that the Jordan identity guarantees that the identities $$\begin{aligned}
		L(x,y) Q(x) &= 2 Q(Q(x)(y),x) - Q(x)  L(y,x),\\ 
		2 L(x,y) Q(x) &= Q(x, Q(x) (y)) + Q(x) L(y,x),\\
		Q(x) Q(y) &= 2 L(x,y)^2 - L(Q(x)(y),y),
	\end{aligned}$$ hold for all $x,y$ in any JB$^*$-triple. The first two identities lead to \begin{equation}\label{eq cube of L(x,y) 0} \begin{aligned} 3 L(x,y) Q(x) =  2 Q(Q(x)(y),x) + Q(x, Q(x) (y)), 
		\end{aligned} 
	\end{equation} for all $x,y$ in any JB$^*$-triple. Therefore, by combining \eqref{eq cube of L(x,y) 0} with the third identity above we arrive at \begin{equation}\label{eq cube of L(x,y)} \begin{aligned} 2 L(x,y)^3 & = L(x,y) 2L(x,y)^2= L(x,y) \left( Q(x) Q(y) + L(Q(x)(y),y)  \right) \\
			= \frac{2}{3} & Q(Q(x)(y),x)  Q(y)+\frac{1}{3} Q(x, Q(x) (y)) Q(y) + L(x,y) L(Q(x)(y),y),
		\end{aligned} 
	\end{equation} for all $x,y$ in any JB$^*$-triple.\smallskip
	
	Let us take $a$ and $b$ in $E$ such that $a\precsim_t b$ and $b\precsim_t a$. Set $c= a-b$ and observe that $Q(a) (c) = Q(b) (c) =0$ in our case. So, by applying \eqref{eq cube of L(x,y)} with $x=a,$ $y=c$ and $x=b, y=c,$ respectively, we get $$L(a,c)^3 = L(b,c)^3 =0.$$ Since $L(a,c)$ and $L(b,c)$ are $3$-nilpotent operators in $B(E)$, where $E$ is finite dimensional, we can apply the standard (matrix) trace on $B(E)$, denoted by $\hbox{tr}$, to deduce that $ \hbox{tr} (L(a,c)) = \hbox{tr} (L(b,c))=0$. Note that $L(c,c) = L(a,c) -L(b,c),$ and hence $\hbox{tr} (L(c,c)) =0$.\smallskip  
	
For a finite-dimensional complex Banach space $X$, any Hermitian operator $T \in B(X)$ (in the sense of Lumer) is diagonalizable with real spectrum. Consequently, if $\sigma(T) \subseteq [0, \infty)$, then $\hbox{tr}(T) = 0$ if and only if $T = 0$. Since, by the axioms defining JB$^*$-triples, $L(c,c)$ is a hermitian operator with non-negative spectrum and zero trace, we easily deduce that $L(c,c)=0$, which is equivalent to $c= a-b=0$ (note that $\|c\|^3 = \|\{c,c,c\}\|\leq \|c\| \|L(c,c)\|$).
\end{proof}

The anti-symmetry of the relation $\precsim_t$ on general JB$^*$-triples is established next. 

\begin{theorem}\label{t anti-syymmetry in JBstar triples} Let $E$ be a JB$^*$-triple. Then the relation $\precsim_t$ is anti-symmetric on $E$.
\end{theorem}

\begin{proof} Let us take $a$ and $b$ in $E$ such that $a\precsim_t b$ and $b\precsim_t a$. By the Gelfand-Naimark theorem for JB$^*$-triples (cf. \cite[Propositions 1 and 2 and Theorem 1]{FriRuss86GN}), there exists a family of Cartan factors $\{C_j:j\in \Gamma\}$ and an isometric triple embedding $\Phi: E\hookrightarrow \bigoplus_{j\in \Gamma}^{\ell_{\infty}} C_j$. We write $\Phi (a) = (a_j)_{j\in \Gamma}$ and $\Phi (b) = (b_j)_{j\in \Gamma}$, where $a_j,b_j\in C_j$ for all $j\in \Gamma$. The conditions $a\precsim_t b$ and $b\precsim_t a$ imply that  $\Phi(a)\precsim_t \Phi(b)$ and $\Phi(b)\precsim_t \Phi(a)$, and thus $a_j\precsim_t b_j$ and $b_j\precsim_t a_j$ in $C_j$ for all $j\in \Gamma$.\smallskip
	
	Cartan factors of type $1,$ $2,$ and $3$ are JB$^*$-subtriples of some $B(H)$, and the same occurs to every Cartan factor of type 4 or spin (see, for example, \cite{IsidroHerves1992}). Therefore, if $C_j$ is a Cartan factor of type 1-4, it can be considered as a JB$^*$-subtriple of a C$^*$-algebra $A$, and hence Proposition~\ref{p anti-syymmetry in Cstar algebras} implies that $a_j = b_j$.\smallskip
	
	If $C_j$ is a Cartan factor of type $5$ or $6$, it is finite dimensional, and thus Proposition~\ref{p anti-syymmetry in finite dimensional JBstar triples} proves that $a_j =b_j$. \smallskip
	
	We have therefore proved that $a_j = b_j$ for all $j\in \Gamma$, consequently $\Phi(a) = \Phi (b),$ and $a=b$.   
\end{proof}

The previous theorem implies the following important consequence.	

\begin{corollary}\label{c injectivity is automtic for preserevers of trunc in both directions} Let $E$ and $F$ be JB$^{*}$-triples, and let $\Delta : E \to F$ be a (not necessarily linear nor continuous) mapping preserving truncations in both directions, i.e., $a\precsim_t b$ in $E$ if and only if $\Delta (a)\precsim_t \Delta (b)$ in $F$. Then $\Delta$ is injective.    
\end{corollary}

\begin{proof} Suppose that $\Delta (a) = \Delta (b)$ for $a,b\in E $. Clearly $\Delta (a)\precsim_t \Delta (b)$ and $\Delta (b)\precsim_t \Delta (a)$, and hence the hypothesis on $\Delta$ implies that $a \precsim_t b$ and $b \precsim_t a$. Theorem~\ref{t anti-syymmetry in JBstar triples} assures that $a =b$.
\end{proof}	

Note that the conclusion in the previous corollary is new even in the case of C$^*$-algebras and $B(H)$ spaces.  

\section{Linear dependence in terms of truncations in JB$^*$-triples}\label{sec: linear dependence}

We begin this section by introducing some notation. Let $a$ be an element in a JB$^*$-triple $E$. The sets $\{a\}_{\precsim_t}^{+}$ and $\{a\}_{\precsim_t}^{-}$ are defined as follows: 
$$\{a\}_{\precsim_t}^{+} = \{a\}_{\precsim_t,E}^{+} :=\{x\in E: a\precsim_t x\}, \hbox{ and }$$ 
$$\{a\}_{\precsim_t}^{-} = \{a\}_{\precsim_t,E}^{-} :=\{x\in E: x\precsim_t a\}.$$

Let $E$ be a JBW$^*$-triple with predual $E_{*}$. The extreme points of the closed unit ball of $E_*$ are called \emph{pure atoms}, or simply \emph{atoms}. The symbol $\partial_e(B_{E_{*}})$ will denote the set of all atoms of $E$. A celebrated result by Y. Friedman and B. Russo shows that for each $\varphi \in \partial_e(B_{E_{*}})$ there exists a unique minimal tripotent $e = e(\varphi) \in E$ satisfying $P_2(e)(x) = \varphi(x)e$ for all $x \in E$ (cf. \cite[Proposition 4]{FriRu_structure_1985}).  For an atomic JBW$^*$-triple $E$, $E_*$ is the norm closure of the span of the atoms of $E$ \cite[Theorem 1]{FriRu_structure_1985}.\smallskip	

According to Bre\v{s}ar and \v{S}emrl \cite{BreSem_locally_1999}, two linear operators with point-wise dependent images are either globally linearly dependent or have their ranges restricted to a single one-dimensional subspace. Using this result, Mao and Ji \cite[Proposition 2.2]{MaoJi_truncations_2024} show that two distinct non-zero operators $a, b \in {B}({H})$ are linearly independent if and only if they share a common non-zero truncation, i.e., $\left(\{a\}_{\precsim_t}^{-} \cap \{b\}_{\precsim_t}^{-}\right) \setminus \{0\} \neq \emptyset$.\smallskip

The main goal of this section is to explore whether the conclusion in Mao and Ji's paper holds for pairs of elements in general Cartan factors. As we shall see in the following subsections, excluding two surprising pathologies affecting three-dimensional spin factors (see Theorem~\ref{spin factor}) and type 3 Cartan factors (see Theorem~\ref{type 3}), the existence of a non-zero common truncation characterises linear independence (see Proposition~\ref{prop: characterization_type_i}, Theorem~\ref{type 2}, Corollary~\ref{corollary spin factor}, Theorem~\ref{type 6}, Corollary~\ref{type 5}, and Theorem~\ref{type 3}).\smallskip    

We recall that the rank of a JB$^*$-triple $E$ is the maximum cardinality of a set of pairwise orthogonal non-zero elements in $E$. We say that $E$ is of \emph{finite rank} if its rank is a finite cardinal number $n \in \mathbb{N}$, in such a case, $E$ is isomorphic as a $JB^*$-triple to a finite $\ell_\infty$-sum of Cartan factors of finite rank (cf. \cite{BunChu1992,BeLoPeRo2004}).\smallskip

We begin with a result characterising when two elements in an atomic JBW$^*$-triple $E$ admit a non-zero common truncation in terms of the atoms of $E$.

\begin{proposition}\label{2a}
	Let $E$ be an atomic JBW$^*$-triple and let $a, b$ be two non-zero elements in $E$ with $a\neq b$. Then $\{a\}_{\precsim_t}^{-} \bigcap \{b\}_{\precsim_t}^{-}\neq \{0\}$ if and only if 
	there exists an atom $\varphi \in \partial_e (B_{E_*})$ with $\varphi(a-b)=0$ and $\varphi(a)\neq 0$.
\end{proposition}	

\begin{proof} $(\Rightarrow)$ Suppose there exists an element $x\in \left(\{a\}_{\precsim_t}^{-}  \bigcap \{b\}_{\precsim_t}^{-}\right)\big\backslash\{0\}$, then $a$ and $b$ can be written in the form 
	$$
	\begin{aligned}
		a=&x+P_1(r)(a)+P_0(r)(a) ,\\
		b=&x+P_1(r)(b)+P_0(r)(b),
	\end{aligned}$$
	where $0\neq r$ stands for the range tripotent of $x$ in $E$ (cf. Remark~\ref{r characterization of being a truncation in terms of q-annihilators}).\smallskip
	
	Proposition 5.1 in  \cite{LiLiuPe_minimal_2025} guarantees the existence of a minimal tripotent $e$ satisfying $e\leq r$. By \cite[Proposition 4]{FriRu_structure_1985}, $e$ is supported at a unique $\varphi_{e}\in \partial_e (B_{E_*})$ given by  $P_2(e)(z)=\varphi_{e} (z) e$ for all $z \in E$. In particular, $E_2 (e)\subseteq E_2(r)$. Since $r$ is the range tripotent of $x$ in $E$, the element $P_2(e) (x)=\varphi_e (x) e$ must be non-zero. Otherwise, working on the JBW$^*$-algebra $E_2(r),$ and by the uniqueness of the triple product on $E_2(r)$ (\cite[Proposition 5.5]{Kaup_riemann_1983}), we get $$0=P_2(e) (x)= Q(e) Q(e) (x)\Leftrightarrow 0=Q(e) (x)= \{e,x,e\} = 2 (e\circ_{r} x)\circ_{r} e - e\circ_{r} x.$$ Since $e$ is a projection in $E_2(r)$ and $x$ is a positive element whose range projection is $r$, we have $0=Q(e) (x) = 2 (e\circ_{r} x)\circ_{r} e - e\circ_{r} x$ in $E_2(r)$, which is equivalent to say that $e\perp x$ and to $e\circ_r x=0$ in $E_2(r)$ and in $E$ (cf. \cite[4.1.14]{HancheOlsenStormer1984}). By the separate weak$^*$-continuity of the Jordan product of $E_2(r)$, we arrive at $e= r\circ_r e = 0$, which contradicts the minimality of $e$. \smallskip
	
	If we compute the images of $a$ and $b$ under $\varphi_e$, we deduce from the inclusion $E_2(e) \subseteq E_2(r)$ that $\varphi_e(a) = \varphi_e(x) = \varphi_e(b) \neq 0$.\smallskip

	$(\Leftarrow)$ Suppose now that there exists $\varphi\in\partial_e(B_{E_*})$ such that $0\neq \varphi(a)=\varphi(b)=\lambda\in\mathbb{C}$. By \cite[Proposition 4]{FriRu_structure_1985} there exists a unique minimal tripotent $e$ in $E$ satisfying $\varphi(z)e=P_2(e)(z)$ for all $z\in E$. Hence we deduce that $P_2(e)(a) =\lambda e= P_2(e)(b)$ by hypothesis. Consider the element $x_0=\lambda e$ in $E$. It is easy to check that $$ 
	\begin{aligned}
		\{x_0,x_0,x_0\}&=|\lambda|^2\lambda e=\lambda^2 \overline{\varphi(a)} e= \lambda^2 Q(e)P_2(e)(a) \\
		&= \lambda^2 Q(e)(a) = \{\lambda e,a,\lambda e\} = \{x_0,a,x_0\},
	\end{aligned}
	$$  and similarly 
	$\{x_0,x_0,x_0\} = \{x_0,b,x_0\},$
	which implies that $$ x_0\in \left(\{a\}_{\precsim_t}^{-}\bigcap \{b\}_{\precsim_t}^{-}\right)\big\backslash\{0\}.$$
\end{proof}

Proposition~\ref{2a} immediately yields the following result.

\begin{corollary}\label{c linear dependence for extreme point}
	Let $E$ be an atomic JBW$^*$-triple and let $a, b\in E$ be two non-zero elements with $a\neq b$. Then $\{a\}_{\precsim_t}^{-} \bigcap \{b\}_{\precsim_t}^{-} = \{0\}$ if and only if for each $\varphi\in \partial_e(B_{E_*}),$ the condition $\varphi(a)=\varphi(b)$ implies that  $\varphi(a)=\varphi(b)=0$.
\end{corollary}

Linearly dependent elements in a general JB$^*$-triple admit no non-zero common truncations.  

\begin{lemma}\label{l sufficient from linear dependence} Let $a,b$ be two non-zero linearly dependent elements in a JB$^*$-triple $E$ with $a\neq b$. Then $\{a\}_{\precsim_t}^{-} \bigcap \{b\}_{\precsim_t}^{-} = \{0\}$.
\end{lemma}

\begin{proof} By hypotheses, $b= \alpha a,$ for some $\alpha\neq 0$ and $\alpha\neq 1$, and $x\in \{a\}_{\precsim_t}^{-} \bigcap\{b\}_{\precsim_t}^{-}$, we have $ \{x,a,x\}= \{x,x,x\} = \{x,b,x\} = \overline{\alpha} \{x,a,x\}$, which implies that $x =0$.\smallskip 
\end{proof}

Along the subsequent subsections we shall explore the concrete cases associated with the different types of Cartan factors. 

\subsection{Type 1 Cartan factors}\label{subsec:type 1} \ 

As commented in subsection~\ref{sec: definitions_terminology}, type 1 Cartan factors are Banach spaces ${B}(H,{K})$ of bounded linear operators between any pair of complex Hilbert spaces $H$ and $K$ equipped with the triple product defined in \eqref{eq: def_triple_prod_C_ast}. \smallskip

It is known that minimal tripotents in ${B}(H,{K})$ are of the form $\xi \otimes \eta$ where $\xi$ lies in the unit sphere of $K$ and $\eta$ belongs to the unit sphere of $H$, where $(\xi \otimes \eta) (\zeta) = \langle \zeta | \eta \rangle \xi$ for all $\zeta\in H$. Inspired by \cite[Proposition 2.2]{MaoJi_truncations_2024} we establish the next conclusion. 

\begin{proposition}\label{prop: characterization_type_i} Let $a,b\in {B}(H,{K})$ be two non-zero operators with $a\neq b$. Then $\{a\}_{\precsim_t}^{-} \bigcap \{b\}_{\precsim_t}^{-}= \{0\}$ if and only if $a$ and $b$ are linearly dependent.
\end{proposition}

\begin{proof} The implication $(\Leftarrow)$ follows from Lemma~\ref{l sufficient from linear dependence}.\smallskip 
	
	$(\Rightarrow)$ Assume now that $a$ and $b$ are linearly independent. If there exists a unit vector $\xi \in H$ such that $a(\xi)$ and $b(\xi)$ are linearly independent, we can find a unit vector $ \eta \in \text{span}\{a(\xi), b(\xi)\} \subseteq K$ such that $\langle  b(\xi) - a(\xi) | \eta\rangle = 0$, i.e.  $\lambda = \langle a(\xi) | \eta \rangle = \langle b(\xi) | \eta \rangle \neq 0$. So, by defining $ c := \lambda \eta\otimes \xi$ we get $$ \{c,c,c\} = |\lambda|^2 \lambda \eta \otimes \xi = \{c,a,c\} = \{c,b,c\},$$ which implies that $ c\in \left(\{a\}_{\precsim_t}^{-} \bigcap \{b\}_{\precsim_t}^{-} \right)\big\backslash\{0\}$. This contradicts the assumptions.\smallskip
	
	We can therefore assume that $a(\xi)$ and $b(\xi)$ are linearly dependent for all $\xi \in H$. Then, by \cite[Theorem 2.3]{BreSem_locally_1999} $a$ and $b$ are linearly dependent or there exists a unit vector $\eta \in K$ such that $a(H), b(H) \subset \hbox{span}\{\eta\}$. Hence, $a$ and $b$ are rank-one operators with $a = \eta \otimes \xi_a$ and $b = \eta \otimes \xi_b$ for some $\xi_a, \xi_b \in H$. Moreover, we can assume that $\xi_a$ and $\xi_b$ are linearly independent, otherwise $a$ and $b$ are linearly dependent which gives the desired statement. Thus, there exists a unit vector $\zeta \in \text{span}\{\xi_a, \xi_b\}$ such that $\langle \xi_b -\xi_a | \zeta \rangle = 0 $. By taking $ \lambda = \langle \zeta | \xi_b \rangle = \langle \zeta |  \xi_a \rangle \neq 0$, and $c = \lambda \eta \otimes \zeta,$ it follows that $ c $ lies in $\left(\{a\}_{\precsim_t}^{-} \bigcap \{b\}_{\precsim_t}^{-} \right)\big\backslash\{0\}$. 
\end{proof}

\subsection{Type 2 Cartan factors}\label{subsec: type 2}\ 

Let us take a complex Hilbert space $H$ endowed with a conjugation $j: H \rightarrow H$, and consider an arbitrary type 2 Cartan factor $C$ of the form
$$C = {B}(H)_{\text{skew}}=\{ x\in {B}(H) :  x^t=jx^*j=-x\}. $$ We shall keep this notation along this subsection.\smallskip

We begin by establishing a couple of technical lemmas.

\begin{lemma}\label{a} Let $x$ be an element in $C={B}(H)_{\text{skew}}$. Then the following properties hold: 
	\begin{enumerate}[$(a)$]
		\item  $\langle x(\xi) | j(\xi)\rangle=0,$ for all $\xi\in H$; 
		\item If $\langle x(\xi) |  j(\eta)\rangle=0,$ for some $\xi,\eta\in H$, then $\langle x(\eta) | j(\xi) \rangle=0$.
	\end{enumerate}
\end{lemma}

\begin{proof}
	\noindent $(a)$ Take an arbitrary $\xi\in H$. It follows from the definitions that
	\begin{equation*}\begin{split}
			\langle x(\xi) | j(\xi)\rangle&=-\langle x^t (\xi) | j(\xi)\rangle =-\langle jx^*j (\xi) | j(\xi) \rangle \\
			&=-\langle \xi | x^*j(\xi)\rangle =-\langle x(\xi) | j(\xi)\rangle,
	\end{split}\end{equation*} which assures that $\langle x (\xi) ,j(\xi)\rangle=0$.\smallskip
	
	\noindent$(b)$ If $\langle x(\xi) | j(\eta)\rangle=0$ for some $\xi,\eta\in H$, it follows that  
	\begin{equation*}\begin{split}
			\langle x(\eta) | j(\xi)\rangle &=-\langle x^t(\eta) | j(\xi)\rangle =-\langle jx^*j(\eta)  | j(\xi)\rangle\\
			&=-\langle \xi  | x^*j(\eta)\rangle =-\langle x(\xi)  | j(\eta)\rangle=0,
	\end{split}\end{equation*}
	as it was claimed. 
\end{proof}

\begin{lemma}\label{c}
	The intersection of   $C={B}(H)_{\text{skew}}$ with the set of rank-one operators in $B(H)$ reduces to the zero operator.
\end{lemma}

\begin{proof} Suppose $a\in C$ is a rank-one operator in $B(H)$, that is, there exist some $\xi,\eta\in H$ such that $a=\eta\otimes \xi$. Thus 
	$$\eta\otimes\xi=a=-a^t=-ja^*j=-j(\xi)\otimes j(\eta).$$ If $j(\xi)$ and $j(\eta)$ are non-zero (which can be always assumed), there exist scalars $\alpha, \beta\in\mathbb{C}$ such that $j(\xi)=-\alpha\eta,$ $j(\eta)=\beta\xi $, and $\alpha \overline{\beta}=1$. Applying $j$ on the first identity, we obtain  $$\xi=-\overline{\alpha} j(\eta) =-\overline{\alpha}\beta \xi=-\xi,$$ which implies that $\xi=0$, and therefore $a=0$ as desired. 
\end{proof}

The main conclusion for the case of type 2 Cartan factors.

\begin{theorem}\label{type 2} Let $H$ be a complex Hilbert space with $\dim (H)\ge 3$, and let $a,b$ be non-zero elements in $C= {B}(H)_{\text{skew}}$ with $a\neq b$. Then $\{a\}_{\precsim_t}^{-} \bigcap \{b\}_{\precsim_t}^{-}=\{0\}$ if and only if $a$ and $b$ are linearly dependent.
\end{theorem}

\begin{proof}$(\Leftarrow)$ The proof given for the sufficient implication in Proposition~\ref{prop: characterization_type_i} remains valid here. Since $B(H)_{\text{skew}} $ is a subtriple of $B(H)$ the desired implication also follows from Proposition~\ref{prop: characterization_type_i} or from \cite[Proposition 2.2]{MaoJi_truncations_2024}. \smallskip
	
	\noindent $(\Rightarrow)$ Suppose now that $\{a\}_{\precsim_t}^{-} \bigcap \{b\}_{\precsim_t}^{-}=\{ 0\}$.\smallskip 
	
	We claim that $a^*(\xi)$ and $b^*(\xi)$ must be linearly dependent for all $\xi$ in $H$. Otherwise, there exists a unit vector $\xi\in H$ such that $a^*(\xi)$ and $b^*(\xi)$ are linearly independent. Define  $H_{\xi}:=\operatorname{span}\{a^*(\xi), b^*(\xi)\}.$ Since $a^*(\xi)-b^*(\xi) \in H_{\xi}$, there exists a unit vector $\eta\in H_{\xi}$ satisfying 
	\begin{equation}\label{eq:0}
		\langle a^*(\xi)-b^*(\xi) | \eta\rangle =0 \Leftrightarrow 
		\langle a^*(\xi) | \eta\rangle =\langle b^*(\xi) | \eta\rangle \neq 0.
	\end{equation} Observe that $(x^*)^t=(x^t)^*,$ for every $x\in {B}(H)$. Therefore $a^*\in C$.  Lemma~\ref{a}$(a)$ now implies that 
	$$ \langle a^*(\xi) | j(\xi)\rangle =\langle b^*(\xi) | j(\xi)\rangle =0.$$
	Since $\eta \in H_{\xi}$ is a linear combination of $a^*(\xi)$ and $b^*(\xi)$, we deduce that
	\begin{equation}\label{eq:2}
		\langle \eta | j(\xi)\rangle=0 \hbox{ (and thus $\langle j(\eta) | \xi \rangle=0$)}.
	\end{equation}
	
	Set $e=\xi\otimes\eta-j(\eta)\otimes j(\xi)$. We claim that $e \neq 0.$ Otherwise, $$\xi\otimes \eta=j(\eta)\otimes j(\xi),$$
	which implies the existence of complex numbers $\alpha$ and $\beta$ satisfying $\xi=\alpha j(\eta)$, $\eta=\beta j(\xi),$ and $\alpha\overline{\beta}=1$. However, this contradicts the conclusion in \eqref{eq:2}.\smallskip
	
	It is easy to see from \eqref{eq:2} that $$
	(\xi\otimes \eta)(j(\eta)\otimes j(\xi))^*
	=(\xi\otimes \eta)(j(\xi)\otimes j(\eta))
	=\langle j(\xi) | \eta\rangle \,\xi\otimes j(\eta)=0,$$ and $$
	(j(\eta)\otimes j(\xi))^* (\xi\otimes \eta) 
	= (j(\xi)\otimes j(\eta)) (\xi\otimes \eta) 
	=\langle \xi | j(\eta)\rangle \,j(\xi)\otimes \eta=0.$$ It follows that $\xi\otimes \eta$ and $j(\eta)\otimes j(\xi)$ are two orthogonal minimal tripotents in $B(H)$, and thus $e$ is a non-zero tripotent in $C$.\smallskip
	
	Moreover, as seen in \eqref{eq:0} the scalar $\lambda=\langle a(\eta) | \xi\rangle =\langle b(\eta) | \xi\rangle$ is not zero, and clearly $ z=\lambda e\in C= {B}(H)_{\mathrm{skew}}.$ We compute next the triple products $\{z,z,z\}$ and $\{z,a,z\}$. In the first case
	$$\{z,z,z\} = |\lambda|^2 \lambda \{e,e,e\} = |\lambda|^2 \lambda e = |\lambda|^2 z = |\langle a(\eta) | \xi\rangle |^2 z.$$
	On the other hand,
	$$\begin{aligned}
		\{z,a,z\}
		=&\,za^*z = \lambda^2 e a^* e  = \lambda^2
		e\big( a^*(\xi)\otimes \eta- a^*(j(\eta))\otimes j(\xi)\big)\\
		=\lambda^2 
		\Big(
		\langle \ &a^*(\xi) | \eta\rangle \xi\otimes \eta
		-\underbrace{\langle a^*(\xi) | j(\xi)\rangle}_{\text{by Lemma~\ref{a}$(a)$ }= 0 } j(\eta)\otimes \eta\\
		\qquad
		-&\underbrace{\langle a^*j(\eta) |  \eta\rangle}_{\text{by Lemma~\ref{a}$(a)$ }=0} \xi\otimes j(\xi)
		+\langle a^*j(\eta) | j(\xi)\rangle j(\eta)\otimes j(\xi)
		\Big)\\
		=\lambda^2 
		\Big(
		\overline{\lambda}& \xi\otimes \eta
		-\langle jaj^2 (\eta) | j(\xi)\rangle j(\eta)\otimes j(\xi)
		\Big)%\\
		%=&\lambda^2 \Big( \langle a^*(\xi) | \eta\rangle \xi\otimes \eta -\langle \xi | a(\eta) \rangle j(\eta)\otimes j(\xi)\Big) \\
		=\lambda^2 \Big( \overline{\lambda} \xi\otimes \eta - \overline{\lambda}\ j(\eta)\otimes j(\xi)\Big)\\ 
		= \lambda^2  \ 
		\overline{\lambda} \
		&\Big(\xi\otimes \eta-j(\eta)\otimes j(\xi)\Big) = |\lambda|^2 \lambda e = |\langle a(\eta),\xi\rangle |^2 z.
	\end{aligned}$$ The last two identities prove that $\{z,z,z\}=\{z,a,z\},$ and consequently $z\in \{a\}_{\precsim_t}^{-}\backslash\{0\}$.\smallskip
	
	Now, having in mind that $\langle (a^*-b^*)(\xi) | \eta\rangle =0$ and $a^*-b^*\in{B} (H)_{\mathrm{skew}}$, we deduce that $$
	\begin{aligned}
		\{e,a-b,e\}
		&= e(a^*-b^*)e = e\big(( (a^*-b^*)(\xi))\otimes\eta - ((a^*-b^*)j(\eta))\otimes j(\xi)\big) \\
		=&\,\langle (a^*-b^*)(\xi) | \eta\rangle \xi\otimes \eta
		- \langle (a^*-b^*)j(\eta) | \eta\rangle \xi\otimes j(\xi)\\
		-&\langle (a^*-b^*)(\xi) | j(\xi)\rangle j(\eta)\otimes \eta
		+\langle (a^*-b^*)j(\eta) | j(\xi)\rangle j(\eta)\otimes j(\xi)\\
		=& \langle (a^*-b^*)(\xi) | \eta\rangle \ \xi\otimes \eta
		-\langle (a^*-b^*)j(\eta) | \eta\rangle \ \xi\otimes j(\xi)\\
		&-\langle (a^*-b^*)\xi | j(\xi)\rangle j(\eta)\otimes \eta
		- \langle j(a-b)(\eta) | j(\xi)\rangle j(\eta)\otimes j(\xi)\\
		%=&\,\langle (a^*-b^*)\xi | \eta\rangle \xi\otimes \eta -\langle (a^*-b^*)j(\eta) | \eta\rangle \xi\otimes j(\xi)\\
		%&-\langle (a^*-b^*)\xi | j(\xi)\rangle j(\eta)\otimes \eta +\langle \xi | (a-b)\eta \rangle j(\eta)\otimes j(\xi)\\
		=&\, \underbrace{\langle (a^*-b^*)(\xi) | \eta\rangle}_{\hbox{by \eqref{eq:0} } = 0} \xi\otimes \eta
		-\underbrace{\langle (a^*-b^*)j(\eta) | \eta\rangle}_{\text{by Lemma~\ref{a}$(a)$}=0} \xi\otimes j(\xi)\\
		-&\underbrace{\langle (a^*-b^*)(\xi) | j(\xi)\rangle}_{\text{by Lemma~\ref{a}$(a)$}=0} j(\eta)\otimes \eta
		- \underbrace{\langle (a^*-b^*)(\xi) | \eta \rangle}_{\hbox{by \eqref{eq:0} } = 0} \ j(\eta)\otimes j(\xi)=0,
	\end{aligned}$$
	which shows that $\{e,a,e\}=\{e,b,e\}$, and consequently, $$
	\{z,z,z\}
	=\{z,a,z\}
	=\lambda^2\{e,a,e\}
	=\lambda^2\{e,b,e\}
	=\{z,b,z\}.$$ Therefore $z\in\{b\}_{\precsim_t}^{-}\backslash\{0\}$. This yields $
	z\in \left(\{a\}_{\precsim_t}^{-} \bigcap  \{b\}_{\precsim_t}^{-} \right)\big\backslash\{0\},$ which contradicts the assumptions. This finishes the proof of the claim.\smallskip
	
	We have therefore shown that $a^*(\xi)$ and $b^*(\xi)$ are linearly dependent for every (unit) vector $\xi\in H$. According to \cite[Theorem 2.3]{BreSem_locally_1999}, $a^*$ and $b^*$ are linearly dependent or $a^*$ has rank -one. However, since $a^*\in{B}(H)_{\mathrm{skew}}$, Lemma~\ref{c} implies that $a^*=0$, which contradicts the hypothesis that $a\neq 0$. Therefore, $a^*$ and $b^*$ are linearly dependent, and thus $a=-ja^*j$ and $b=-jb^*j$ are also linearly dependent.
\end{proof}

\subsection{Type 4 Cartan factors}\label{subsec: spin factors}\ 

We now turn our attention to type $4$ Cartan factors, also known as spin factors. As recalled in Section~\ref{sec: definitions_terminology}, a spin factor is a complex Hilbert space $S$ equipped with a complete inner product $\langle \cdot \mid \cdot \rangle$ and a conjugation $x \mapsto \overline{x}$, whose triple product and norm are given by 
$$ \{x,y,z\} = \langle x \mid y \rangle z + \langle z \mid y \rangle x - \langle x \mid \overline{z} \rangle \overline{y}, $$
and 
$$ \| x\|^2 = \langle x \mid x \rangle + \sqrt{\langle x \mid x \rangle^2 - |\langle x \mid \overline{x}\rangle|^2}, $$
respectively. Throughout this subsection, we assume $\dim(S) \ge 3$, since for dimensions $1$ and $2$ we have $S = \mathbb{C}$ and $S = \mathbb{C} \oplus^{\ell_{\infty}} \mathbb{C}$, respectively, and the latter is not a factor.

\begin{remark}\label{rem: spin_factor_properties}
	Let $S$ be a spin factor. Every maximal or complete tripotent in $S$ is unitary.  We additionally know that for each minimal tripotent $e \in S$, there exist self-adjoint unit vectors $a, b \in S$ with $\langle a \mid b \rangle = 0$ such that $e = \frac{1}{2}(a+ib)$. Consequently, the Peirce spaces associated with $e$ are given by 
	$$ S_2(e) = \mathbb{C}e, \quad S_0(e) = \mathbb{C}\overline{e} = \mathbb{C}\tfrac{a-ib}{2}, \quad \text{and} \quad S_1(e) = \{a,b\}^{\perp_2}, $$ where the symbol $\perp_2$ denotes Euclidean orthogonality in the underlying Hilbert space. 
\end{remark}

Let $E$ be a JB$^*$-triple and let $e_1,e_2,u$ be tripotents in $E$. We say that $(e_1,u,e_2)$ is a \emph{trangle} in $E$ if $e_1\perp e_2,$
$u\in E_1(e_1)\cap E_1(e_2),$  $e_1,e_2\in E_2(u)$, and $\{u,e_1,u\} = e_2$.\smallskip

The main characterisation of linear dependence in terms of truncations in the setting of spin factors is established in the following theorem.

\begin{theorem}\label{spin factor}
	Let $S$ be a spin factor and let $a, b \in S$ be non-zero elements with $a\neq b$. Then the following statements hold:
	
	\noindent $(1)$ If $\dim(S) = 3$ one of the following statements holds:
	\begin{enumerate}[$(a)$]
		\item The element $a-b$ is not a scalar multiple of a minimal tripotent in $S$, and  $\{a\}_{\precsim_t}^{-}\bigcap \{b\}_{\precsim_t}^{-}=\{0\}$ if and only if $a$ and $b$ are linearly dependent.
		\item The element $a-b$ is a scalar multiple of a minimal tripotent in the spin factor $S$, and  $\{a\}_{\precsim_t}^{-} \bigcap \{b\}_{\precsim_t}^{-}= \{0\}$ if and only if there exist minimal tripotents $e_1, e_2$ and a rank-$2$ tripotent $u$ in $S$ such that  $(e_1, u, e_2)$ is a trangle in $S$, $ a = \alpha_1^a e_1 + \beta u,$ and $b = \alpha_1^b e_1 + \beta u,$ for some $\alpha_1^a, \alpha_1^b, \beta \in \mathbb{C}$.\smallskip 
		
		\noindent In particular, if $\beta \neq 0$, the elements $a$ and $b$ are linearly independent, and neither is a scalar multiple of a minimal tripotent.
	\end{enumerate}
	
	\noindent$(2)$ If $\dim(S) \ge 4$, we have $\{a\}_{\precsim_t}^{-}\bigcap \{b\}_{\precsim_t}^{-} = \{0\}$ if and only if $a$ and $b$ are linearly dependent.
\end{theorem}

\begin{proof} Since spin factors have rank $2$ (cf. \cite[Table 1, p. 210]{Kaup_real_1997}), $a-b$ decomposes in the form $a-b = \lambda_1 e_1 + \lambda_2 e_2$, where $e_1, e_2 \in S$ are orthogonal minimal tripotents and $\lambda_1, \lambda_2 \ge 0$ (\cite[Proposition 4.5 and Remark 4.6]{BunChu1992} or the discussion in \cite[\S 3]{Pe2023RIMS}). Thus, there exist self-adjoint unit vectors $\xi_1, \xi_2 \in S$ with $\langle \xi_1 \mid \xi_2 \rangle = 0$ such that $e_1 = \frac{1}{2}(\xi_1+i\xi_2)$ and $e_2 = \frac{1}{2}(\xi_1-i\xi_2)$. The Peirce decomposition with respect to $e_1$ reads 
	$$ S = S_0(e_1) \oplus S_1(e_1) \oplus S_2(e_1) = \mathbb{C}e_2 \oplus S_1(e_1) \oplus \mathbb{C}e_1. $$	
	
	\noindent $(1)$ If $\dim(S) = 3$, there exists a self-adjoint unit vector $\xi_3 \in S$ such that $S_1(e_1) = \mathbb{C}\xi_3$. Hence $S \cong S_2(\mathbb{C})$, the space of $2 \times 2$ symmetric complex matrices. The element $u = \xi_3$ is a rank-$2$ unitary tripotent forming a trangle $(e_1, u, e_2)$ represented by 
	$$ e_1 = \begin{pmatrix} 1 & 0 \\ 0 & 0 \end{pmatrix}, \quad e_2 = \begin{pmatrix} 0 & 0 \\ 0 & 1 \end{pmatrix}, \quad \text{and} \quad u = \begin{pmatrix} 0 & 1 \\ 1 & 0 \end{pmatrix}. $$
	Under this identification, $a$ and $b$ are represented as symmetric complex matrices of the form
	\begin{equation}\label{eq: a_and_b_rep}
		a \equiv \begin{pmatrix} \alpha_1^a & \beta_a \\ \beta_a & \alpha_2^a \end{pmatrix} \quad \text{and} \quad b \equiv \begin{pmatrix} \alpha_1^b & \beta_b \\ \beta_b & \alpha_2^b \end{pmatrix}.
	\end{equation}
	Therefore,
	\begin{equation}\label{eq: ab_rep}
		a-b = \begin{pmatrix} \lambda_1 & 0 \\ 0 & \lambda_2 \end{pmatrix} = \begin{pmatrix} \alpha_1^a - \alpha_1^b & \beta_a - \beta_b \\ \beta_a - \beta_b & \alpha_2^a - \alpha_2^b \end{pmatrix},
	\end{equation}
	which yields $\beta_a = \beta_b$, $\lambda_1 = \alpha_1^a - \alpha_1^b$, and $\lambda_2 = \alpha_2^a - \alpha_2^b$.\smallskip

	\noindent$(a)$ $(\Rightarrow)$ If $a-b$ is not a multiple of a minimal tripotent, then $\lambda_1 \lambda_2 \neq 0$. Assume $\{a\}_{\precsim_t}^{-} \bigcap \{b\}_{\precsim_t}^{-}= \{0\}$ and consider the minimal tripotents 
	$$ w_{k} = \frac{1}{|\lambda_1|+|\lambda_2|} \begin{pmatrix} \lambda_2 &  (-1)^{k+1} i\sqrt{\lambda_1 \lambda_2} \\ (-1)^{k+1} i\sqrt{\lambda_1 \lambda_2} & -\lambda_1 \end{pmatrix} \ (k=1,2).$$
	By evaluating the pure atomic states $\varphi_{w_k^*}(z) = \operatorname{tr}(z w_k)$ at $a-b$ we get $\varphi_{w_k}(a-b) = 0$ for $k=1,2$. Corollary~\ref{c linear dependence for extreme point} then yields $\varphi_{w_k}(a) = \varphi_{w_k}(b) = 0$, which simplifies to 
	$$ \alpha_1^a \lambda_2 - \alpha_2^a \lambda_1 \pm 2i\beta_a \sqrt{\lambda_1 \lambda_2} = 0. $$
	By subtracting and adding these equations we deduce that $\beta_a = \beta_b = 0$, and since $\lambda_1 = \alpha_1^a - \alpha_1^b$, and $\lambda_2 = \alpha_2^a - \alpha_2^b$, we also get $\det \begin{pmatrix} \alpha_1^a & \alpha_1^b \\ \alpha_2^a & \alpha_2^b \end{pmatrix} = 0$, which proves that $a$ and $b$ are linearly dependent.\smallskip
	
	\noindent The implication $(\Leftarrow)$ is a consequence of Lemma~\ref{l sufficient from linear dependence}.\smallskip	
	
	\noindent $(b)$ If $a-b$ is a multiple of a minimal tripotent, there is no loss of generality in assuming that $\lambda_2 = 0$ in the notation above. Then $a = \alpha_1^a e_1 + \beta u + \gamma e_2$ and $b = \alpha_1^b e_1 + \beta u + \gamma e_2$. \smallskip
	
	\noindent$(\Rightarrow)$ Let us assume that $\left(\{a\}_{\precsim_t}^{-} \bigcap \{b\}_{\precsim_t}^{-}\right)\setminus\{0\} = \emptyset.$ If in the arguments exhibited in the proof of $(a)$ we replace $w_k$ with the minimal tripotents $w = \begin{pmatrix} 0 & 0 \\ 0 & \delta \end{pmatrix}$ (with $|\delta| = 1$) we deduce, via Corollary~\ref{c linear dependence for extreme point}, that $\gamma = 0$. Thus $a = \alpha_1^a e_1 + \beta u$ and $b = \alpha_1^b e_1 + \beta u$. Note that in this case $a$ and $b$ are linearly independent for all non-zero $\beta$ since $a\neq b$. \smallskip
	
	\noindent$(\Leftarrow)$ Suppose now that $a = \alpha_1^a e_1 + \beta u$ and $b = \alpha_1^b e_1 + \beta u$, with $\alpha_1^a-\alpha_1^b\neq 0$. We shall show that 
	$\{a\}_{\precsim_t}^{-} \bigcap \{b\}_{\precsim_t}^{-} = \{0\}.$ Every minimal tripotent in $C\cong\{x\in M_2(\mathbb{C}): x^t = x\}$ is of the form $w = \left(\begin{matrix}
		\alpha_2 &\beta_2 \\
		\beta_2 & \delta_2
	\end{matrix}\right)$ with $\alpha_2,\beta_2,\delta_2\in \mathbb{C}$, $|\alpha_2|^2+ 2 |\beta_2|^2 + |\delta_2|^2 =1,$ and $\alpha_2 \delta_2 -\beta_2^2 =0$. Observe that $P_2 (w) (x) = \varphi_w (x) w,$ for all $x\in C$, where $\varphi_w$ is the unique pure atom of $C$ supported at $w$. Note that $$\varphi_w (a-b) =0 \Leftrightarrow P_2 (w) (a-b) =0 \Leftrightarrow \{w,a-b,w\}=0.$$ However, $0=\{w,a-b,w\} =(\overline{\alpha_1^a-\alpha_1^b}) \left(\begin{matrix}
		\alpha_2^2 &\alpha_2\beta_2 \\
		\alpha_2\beta_2 & \beta_2^2
	\end{matrix}\right)$ implies that $w = \left(\begin{matrix}
		0 &0  \\
		0 & \delta_2
	\end{matrix}\right)$ for some $\delta_2$ of modulus one in $\mathbb{C}$. In such a case $\varphi_w (a) = \varphi_w(b)=0$. The arbitrariness of the minimal tripotent $w$ with $\varphi_w (a-b)=0$ implies, via  Corollary~\ref{c linear dependence for extreme point}, that $\{a\}_{\precsim_t}^{-} \bigcap \{b\}_{\precsim_t}^{-}= \{0\}.$\smallskip
	
\noindent $(2)$ 	$(\Rightarrow)$ Since $\dim(S) \ge 4$, we can pick unit vectors $\xi_3 =\overline{\xi_3}, \xi_4=\overline{\xi_4} \in \{\xi_1,\xi_2\}_S^{\perp}$ with $\xi_3 \perp_2 \xi_4$, and set $v_{12} = \frac{1}{2}(\xi_3 + i\xi_4)$, $v_{21} = \frac{1}{2}(\xi_3 - i\xi_4)$. The span of $\{e_1, v_{12}, e_2, v_{21}\}$ forms a subfactor isomorphic to $M_2(\mathbb{C})$.\smallskip 
	
 If $\{a\}_{\precsim_t}^{-} \bigcap \{b\}_{\precsim_t}^{-}= \{0\}$, by applying Corollary~\ref{c linear dependence for extreme point} to the pure atoms defined by $v_{12}$ and $v_{21},$ respectively, we obtain that $P_2(v_{12}) (a) = P_2(v_{12}) (b) = 0$. We apply the same argument to every pair of orthogonal unit vectors $\xi _{3} =\overline{\xi_3},\xi _{4}=\overline{\xi_4}\in \{\xi _{1},\xi _{2}\}_{S}^{\perp }$ to conclude $P_{1}(e_{1})(a)=P_{1}(e_{1})(b)=0$, so $a,b\in \mathbb{C}e_{1}\oplus \mathbb{C}e_{2}$ (i.e., $a$ and $b$ are diagonal $2\times 2$ matrices). By analysing cases $\lambda_1 \lambda_2 = 0$ and $\lambda_1 \lambda_2 \neq 0$ as in the previous part of the proof, we see that $a$ and $b$ must be linearly dependent.\smallskip
	
	The implication $(\Leftarrow)$ is a consequence of Lemma~\ref{l sufficient from linear dependence}.
\end{proof}

The next corollary deserves to be stated independently. 

\begin{corollary}\label{corollary spin factor}
	Let $S$ be a spin factor and let $a, b \in S$ be non-zero elements with $a\neq b$. Suppose, additionally that $a$ and $b$ are scalar multiples of minimal tripotents. Then $\{a\}_{\precsim_t}^{-}\bigcap \{b\}_{\precsim_t}^{-}= \{0\}$ if and only if $a$ and $b$ are linearly dependent.
\end{corollary}

\begin{remark}\label{r truncations below subtriple} Let $F$ be a JB$^*$-subtriple of a JB$^*$-triple $E$. Suppose that $a,b\in F$. Then $$\{a\}_{\precsim_t,F}^{+} \subseteq \{a\}_{\precsim_t,E}^{+},\hbox{ and } \{a\}_{\precsim_t,F}^{-}\subseteq \{a\}_{\precsim_t,E}^{-}.$$ Therefore, for $\sigma\in\{\pm\}$, we have $$\{a\}_{\precsim_t,F}^{\sigma} \bigcap \{b\}_{\precsim_t,F}^{\sigma}\subseteq  \{a\}_{\precsim_t,E}^{\sigma} \bigcap \{b\}_{\precsim_t,E}^{\sigma}.$$ Note that equality does not necessarily hold in the last statement. Namely consider $E=M_2(\mathbb{C})$ and $F=\{x\in E : x^t = x\}=B(\ell_2^2)_{\text{sym}}$. As seen in the proof of Theorem~\ref{spin factor}$(1)(b)$, the elements $a = \left(\begin{matrix}
		1 & 2\\
		2 & 0
	\end{matrix}\right)$ and $b = \left(\begin{matrix}
		5 & 2\\
		2 & 0
	\end{matrix}\right)$ are linearly independent in $E$ and $F$, $\{a\}_{\precsim_t,F}^{-} \bigcap \{b\}_{\precsim_t,F}^{-}= \{0\}$, and $\{a\}_{\precsim_t,E}^{-} \bigcap \{b\}_{\precsim_t,E}^{-}\neq \{0\}$ (cf. Proposition~\ref{prop: characterization_type_i}).\smallskip
	
	Consider now $F=\left\{\begin{pmatrix}
		\alpha & \beta\\
		0 & 0
	\end{pmatrix} : \alpha,\beta \in \mathbb{C}\right\}$	as a JB$^*$-subtriple of $E$. It is not hard to check that the elements $a = \begin{pmatrix}
		1 & 0 \\
		0 & 0
	\end{pmatrix}$ and $b = \begin{pmatrix}
		0 & 1 \\
		0 & 0
	\end{pmatrix}$ satisfy $\{a\}_{\precsim_t,F}^{+} \bigcap \{b\}_{\precsim_t,F}^{+} = \left\{ \begin{pmatrix}
		1 & 1 \\
		0 & 0
	\end{pmatrix} \right\}$ and $\{a\}_{\precsim_t,E}^{+} \bigcap \{b\}_{\precsim_t,E}^{+} = \left\{\begin{pmatrix} 1&1 \\
		\alpha & \beta
	\end{pmatrix} : \alpha,\beta \in \mathbb{C}\right\}$.
\end{remark}

\subsection{Cartan factors of type 5 and 6}\label{subsec type 5 and 7}\ 

This subsection deals with Cartan factors of type 5 and 6.\smallskip

We note that for any pair of orthogonal minimal tripotents $e_1, e_2$ in a JB$^*$-triple $E$, $e_1+e_2$ is a tripotent and the Peirce $2$-subspace $E_2(e_1+e_2)$ is (isometrically) triple isomorphic to a spin factor or to $\mathbb{C} \oplus^{\ell_{\infty}} \mathbb{C}$ (see \cite[Lemma 3.6]{KalPe_extension_2021}). However, this last conclusion cannot hold when $E$ is a Cartan factor.

\begin{lemma}\label{inner ideal}
	Let $I$ be a JB$^*$-subtriple of a JB$^*$-triple $E$. Suppose that there exists a projection $P : E \to E$ with $P(E) =I$ and $\{I,(Id_{E}-P)(E), I\} =\{0\}$. Then 
	$$\{P(a)\}_{\precsim_t,I}^{-}\bigcap \{P(b)\}_{\precsim_t,I}^{-}
	\subseteq \{a\}_{\precsim_t,E}^{-}\bigcap \{b\}_{\precsim_t,E}^{-},$$ for all $a,b \in E$.
\end{lemma}

\begin{proof} We can clearly assume that $\{P(a)\}_{\precsim_t,I}^{-}\bigcap \{P(b)\}_{\precsim_t,I}^{-} \neq \{0\}$ (and consequently, $P(a),$ $P(b)\neq 0$). Pick $x$ in $\left(\{P(a)\}_{\precsim_t,I}^{-}\bigcap \{P(b)\}_{\precsim_t,I}^{-}\right)\big\backslash\{0\}$ with range tripotent $r = r(x) \in I^{**}= \overline{I}^{w^*}\subseteq E^{**}$. Note that $r$ also is the range tripotent of $x$ in $E^{**}$. Since $I^{**}$ is an inner ideal in $E^{**}$, we have $E_2^{**}(r) \subseteq I^{**}$. We know that $P(a) = x + P_1(r) P(a) + P_0(r) P(a)$. Writing $a = P(a) + (Id_{E}-P)(a)$, and applying $P_2(r)$, it follows from the hypotheses that $\{r, a-P(a), r \} =0$, and hence
	$$P_2(r)(a) = P_2(r)(P(a)) + P_2(r)(a-P(a)) = x,$$ and similarly $P_2(r)(b) = P_2(r)(P(b))= x$. Thus $x \in \left(\{a\}_{\precsim_t}^{-} \bigcap \{b\}_{\precsim_t}^{-}\right)\setminus\{0\}$.
\end{proof}

\begin{remark}\label{rem: truncation_Peirce} An example of a JB$^*$-subtriple satisfying the hypotheses in the previous Lemma~\ref{inner ideal} can be obtained with the Peirce $k$-space $I = E_k(e)$ for $k \in \{0,2\}$ and the corresponding projection $P_k(e)$, where $e$ is any tripotent in a JB$^*$-triple $E$. It follows from Lemma~\ref{inner ideal} that  $$\{P_k(e)(a)\}_{\precsim_t,E_k(e)}^{-}\bigcap \{P_k(e)(b)\}_{\precsim_t,E_k(e)}^{-} \subseteq \{a\}_{\precsim_t,E}^{-}\bigcap \{b\}_{\precsim_t,E}^{-},$$ for all $a,b \in E$, $k \in \{0, 2\}.$
\end{remark}

The next technical lemma gathers an auxiliary result. 

\begin{lemma}\label{l techinal proof of Linear dependence via Peirce-2 subsapces} Let $e_1,\ldots, e_m$ be a family of mutually orthogonal non-zero tripotents in a JB$^*$-triple $E$ with $m\geq 2$. Let $a$ and $b$ be two elements in $E$. Suppose, additionally, that the following hypotheses hold:  
	\begin{enumerate}[$(a)$]\item $\displaystyle a,b\in E_2\left(\sum_{k=1}^m e_k\right)$.
		\item $\displaystyle P_2(e_k)(a-b) \neq 0$ for all  $k\in \{1,2,\ldots, m\}.$
		\item $P_2(e_i+e_k) (a)$ and $P_2(e_i+e_k) (b)$ are linearly dependent for all $i\neq k$ in the set $\{1,2,\ldots, m\}.$  	
	\end{enumerate}		
	Then $a$ and $b$ are linearly dependent.
\end{lemma}

\begin{proof} We shall argue by induction on $m$. The statement in the case $m=2$ is clear since in such a case $a= P_2(e_1+e_2)(a)$, $b= P_2(e_1+e_2)(b)$, and the desired conclusion follows directly from $(c)$. Suppose the statement is true for $m-1$, and let us prove it for $m\geq 3$. Consider the tripotent $\displaystyle  v= \sum_{k=1}^{m-1} e_k$ and the elements $\tilde{a}=P_2(v)(a),$ and $\tilde{b}=P_2(v)(b)$. Clearly $v\perp e_m$, and $\displaystyle P_2(e_k)(\tilde{a} -\tilde{b})= P_2(e_k)(a-b) \neq 0$ for all $1\leq k\leq m-1$. Therefore, $\tilde{a}$ and $\tilde{b}$ (as well as $P_2(e_k)(a)$ and $P_2(e_k)(b)$) cannot be both zero, and it follows from the induction hypothesis that $\tilde{a}$ and $\tilde{b}$ are linearly dependent. There is no loss of generality in assuming that $\tilde{a}$ is non-zero and $P_2(v)(b)= \tilde{b} = \alpha\tilde{a} = \alpha P_2(v)(a),$ for some $\alpha\in \mathbb{C}$. Note that $P_2(e_1) (a) \neq 0$. Otherwise, $P_2 (e_1) (b) = P_2(e_1) P_2 (v) (b) = \alpha P_2(e_1) P_2(v) (a) = \alpha P_2(e_1) (a) =0$, and thus $P_2(e_1) (a-b) =0$, which contradicts the hypothesis $(b)$.\smallskip
	
	If in the above arguments we replace $v$ with $\displaystyle w =e_1+\sum_{k=3}^{m} e_k$, we deduce that $P_2(w) (a)$ and $P_2(w) (b)$ are linearly dependent. If $P_2 (w) (a) = 0,$ it follows from the hypothesis that $$\begin{aligned}
		0\neq& P_2 (e_1) (a-b) =  P_2 (e_1) P_2 (w) (a-b)=-  P_2 (e_1) P_2 (w) (b)= - P_2(e_1)  (b) \\ &= - P_2(e_1) P_2(v)  (b) =  - \alpha P_2(e_1) P_2(v)  (a) =- \alpha  P_2(e_1) P_2(w)  (a)=0,
	\end{aligned}$$ which is impossible. Actually, the previous argument ensures that the elements $P_2(e_1)(a)$ and $P_2 (w) (a)$ are both non-zero. Therefore, there exists $\beta\in \mathbb{C}$ such that $P_2 (w) (b) = \beta P_2 (w) (a).$\smallskip
	
	Note that $$\alpha P_2(e_1) (a) =  \alpha P_2(e_1) P_2(v)({a}) = P_2(e_1) P_2(v) (b) = P_2(e_1) P_2(w) (b) = \beta P_2(e_1) (a), $$ which assures that $\alpha = \beta$.\smallskip
	
Similarly, by considering the tripotent $\displaystyle u=\sum_{k=2}^{m-2} e_k$, we deduce the existence of  $\gamma\in \mathbb{C}$ such that $P_2(u)(b)=\gamma P_2(u)(a)$. Furthermore, $$\alpha P_2(e_2) (a)=  P_2(e_2) (b) = P_2(e_2) P_2(u)(b) =\gamma P_2(e_2) P_2 (u) (a) = \gamma P_2(e_2) (a),$$ which guarantees that $\gamma=\alpha$.\smallskip
	
	It is well known from \cite[$(1.10)$]{Horn_predual_1987} that $$E_2 (e_1+\ldots+e_m) = E_2(v)\oplus E_2(e_{m}) \oplus \Big(E_1(v)\cap E_1(e_{m})\Big),$$ and we have already shown that $P_2(v)(b) = \alpha P_2(v)(a)$, $P_2(w)(b) = \alpha P_2(w)(a)$, $P_2(u)(b)=\alpha P_2(u)(a)$ and $$P_2(e_m) (b) = P_2(e_m) P_2(w) (b) = \alpha P_2(e_m) P_2(w) (a) =\alpha P_2(e_m) (a).$$ We further know that $$ E_1(v)\cap E_1(e_{m}) = \bigoplus_{k=1,\ldots,m-1} E_1(e_k)\cap E_1(e_m).$$ For $k\in \{1,3,\ldots,m-1\},$ by \cite[$(1.10)$]{Horn_predual_1987}, we also know that $E_1(e_k)\cap E_1(e_m)\subseteq E_2(e_k+e_m)\subseteq E_2(w)$, and thus $$\begin{aligned}
		P_1(e_k) P_1(e_m) (b) &= P_1(e_m) P_1(e_k) (b) = P_1(e_m) P_1(e_k) P_2(w) (b) \\
		&= \alpha P_1(e_m) P_1(e_k) P_2(w) (a)	= \alpha P_1(e_m) P_1(e_k) (a).
	\end{aligned}$$ 
	A similar argument but replacing $w$ with $u$ and $e_k$ with $e_2$ gives  $$P_1(e_2)P_1(e_{m})(b)=\alpha P_1(e_{m})P_1(e_2)(a)=\alpha P_1(e_2)P_1(e_{m})(a).$$		%A similar argument but replacing $w$ with $v$ and $e_k$ with $e_1$ gives $P_1(e_1) P_1(e_m) (b) =  \alpha P_1(e_m) P_1(e_1) (a)=  \alpha P_1(e_1) P_1(e_m) (a).$\smallskip
	
	Finally, the previous conclusions lead to $$\begin{aligned}
		b &= P_2(v) (b) + P_2 (e_m) (b) +\sum_{k=1}^{m-1} P_1(e_m) P_1(e_k) (b) \\
		&=\alpha\left( P_2(v) (a) + P_2 (e_m) (a) +\sum_{k=1}^{m-1} P_1(e_m) P_1(e_k) (a) \right)  =\alpha a,
	\end{aligned}$$ which concludes the proof.
\end{proof}

The next technical lemma plays a key role in the remaining arguments. 

\begin{lemma}\label{p0} Let $C$ be a Cartan factor and let $a$ and $b$ be non-zero elements in $C$ with $a\neq b$ and $\{a\}_{\precsim_t}^{-}\bigcap \{b\}_{\precsim_t}^{-}= \{0\}$. If $r = r(a-b)$ is the range tripotent of $a-b$, then $P_0(r)(a) = P_0(r)(b) = 0$.
\end{lemma}

\begin{proof} Let us write $\displaystyle r = \sum_{i \in \Gamma} e_i,$ where $\{e_i : {i \in \Gamma}\}$ is a family of mutually orthogonal minimal tripotents in $C$ (cf. \cite[page 200]{Kaup_real_1997}). Fix a minimal tripotent $w\in C_0(r)$. Note that $w$ is minimal in $C$ by \cite[Lemma 3.3]{CabMarPe_daugavet_2024}. Let $\varphi_w$ denote the unique pure atom of $C$ satisfying $P_2(w) (x) = \varphi_w (x) w$  ($x\in C$). Since $w\in C_{0}(r)$ is a minimal tripotent in $C$ and $a-b\in C_{2}(r)$, we have $\varphi _{w}(a-b)=0$, and Corollary 3.2 applied to $C$ immediately yields $\varphi _{w}(a)=\varphi _{w}(b)=0$.\smallskip
	
We have therefore shown that $\varphi_w(a) =\varphi_w P_0(r) (a) = \varphi_w(b)=\varphi_w P_0(r) (b) = 0,$ for every minimal tripotent $w \in C_0(r)$. Since $C_0(r)$ is also atomic (cf. \cite[Proposition 5.1]{LiLiuPe_minimal_2025}), we conclude that $P_0(r)(a) = P_0(r)(b) = 0$.
\end{proof}

We can now establish the desired criterion of linear dependence in terms of truncations for type 6 Cartan factors. 

\begin{theorem}\label{type 6} Let $C$ be a type $6$ Cartan factor and let $a, b \in C$ be non-zero elements with $a\neq b$. Then $\{a\}_{\precsim_t}^{-} \bigcap \{b\}_{\precsim_t}^{-}=\{0\}$ if and only if $a$ and $b$ are linearly dependent.
\end{theorem}

\begin{proof} The ``if'' implication follows the same lines we presented in previous results (see, for example, Lemma~\ref{l sufficient from linear dependence}). For the ``only if'' implication assume that $\{a\}_{\precsim_t}^{-} \bigcap \{b\}_{\precsim_t}^{-}= \{0\}$. Since $C$ has rank $3$ \cite[Table 1 in page 210]{Kaup_real_1997}, we can write $\displaystyle a-b = \sum_{i=1}^m \lambda_i e_i$ for some $1\leq m \le 3$, where $e_1,\ldots, e_m$ are mutually orthogonal minimal tripotents and $\lambda_1,\ldots,\lambda_m$ are positive numbers (cf. \cite[Proposition 4.5 and Remark 4.6]{BunChu1992}). \smallskip
	
	Set $\displaystyle e = \sum_{i=1}^m  e_i$. We can always find a possibly zero tripotent $v\in C$ such that $e\perp v$ and $e+v$ is unitary in $C$. The JB$^*$-subtriple $C_2(v)$ is another atomic JBW$^*$-triple of $C$, which, if non-zero, has finite rank.\smallskip
	
	If $v=0$ (equivalently, $e$ is a unitary in $C$ and $m=3$), for $i\neq k$ in $\{1,2,3\}$, the Peirce $2$-subspace $C_2(e_i + e_k)$ is a $10$-dimensional spin factor \cite[\S 6.3, \S 6.4]{Hamhalter_finite_2020}. By applying Remark~\ref{rem: truncation_Peirce} together with Theorem~\ref{spin factor} we conclude that if $P_2(e_i+e_k) (a),$ $P_2(e_i+e_k)(b),$ $P_2(e_i+e_k)(a-b)\neq 0$, the elements $P_2(e_i+e_k)(a)$ and $P_2(e_i+e_k)(b)$ are linearly dependent. Observe that the conclusion is trivially true if one of the elements $P_2(e_i+e_k)(a),$ $P_2(e_i+e_k)(b),$ and $P_2(e_i+e_k)(a-b)$ is zero. \smallskip 
	
	By observing that $\displaystyle a-b = \sum_{i=1}^3 \lambda_i e_i$, and thus $P_2(e_k)(a-b) = \lambda_k e_k\neq 0$ ($1\leq k\leq 3$), an application of Lemma~\ref{l techinal proof of Linear dependence via Peirce-2 subsapces} ensures that $a$ and $b$ are linearly dependent.\smallskip
	
	Suppose now that $v\neq 0$. Since $C_0(e) = C_2(v)$, Lemma~\ref{p0} assures that  \begin{equation}\label{eq Peirce 2 of v vanishes} P_2(v) (a) = P_0(e) (a)= P_2(v) (b) = P_0(e) (b)=0.
	\end{equation}
	
	Furthermore, for $1\leq k\leq m<3$, and every minimal tripotent $w\in C_2(v)$, the Peirce $2$-subspace $C_2(e_k + w)$ also is a $10$-dimensional spin factor \cite[\S 6.3, \S 6.4]{Hamhalter_finite_2020}. Note that $P_2(e_k) (a-b) = \lambda_k e_k\neq 0,$ and hence $P_2(e_k+w) (a-b) \neq 0$. By combining Remark~\ref{rem: truncation_Peirce} with Theorem~\ref{spin factor} we conclude that if $P_2(e_k+w)(a)$ and $P_2(e_k+w)(b)$ are both non-zero, then they are linearly dependent. The conclusion is obviously true if one of them is zero.\smallskip
	
	We shall distinguish two cases: \smallskip
	
	\noindent \emph{Case 1:} $\mathbf{m=1}$. In this case, we can write $v = v_1 + v_2$, where $v_1$ and $v_2$ are two orthogonal minimal tripotents. Note that $a -b = \lambda_1 e\neq 0$ is a multiple of a minimal tripotent. If $P_1(e) P_1(v_k) (a) = P_1(e) P_1(v_k) (b) \neq 0$ for some $k\in \{1,2\}$, we consider the JB$^*$-subtriple $C_2 (e+v_k)$. Since $P_2 (e+v_k) (a-b) = \lambda_1 e\neq 0$, the elements $P_2 (e+v_k) (a)$ and $P_2 (e+v_k) (b)$ cannot be both zero, a new application of Remark~\ref{rem: truncation_Peirce} and Theorem~\ref{spin factor} implies that $P_2 (e+v_k) (a)$ and $P_2 (e+v_k) (b)$ are linearly dependent. We can assume that $\alpha P_2 (e+v_k) (a) =  P_2 (e+v_k) (b)$ for some $\alpha \in \mathbb{C}$. Therefore, $$P_1(e) P_1(v_k) (a) = P_1(e) P_1(v_k) (b) =\alpha P_1(e) P_1(v_k) (a) \neq 0,$$ which proves that $\alpha =1$. Therefore $\lambda_1 e = P_2 (e) (a-b) = (1-\alpha) P_2(e) (a) =0,$ which is impossible.  \smallskip
	
	We have therefore shown that $P_1(e) P_1(v_k) (a) = P_1(e) P_1(v_k) (b) = 0$ for all $k$ in $\{1,2\}$. Having in mind \eqref{eq Peirce 2 of v vanishes} we deduce that $$ a = P_2 (e) (a) + P_2 (v) (a) + \sum_{k=1}^2 P_1(e) P_1(v_k) (a) = P_2 (e) (a) \in \mathbb{C} e, \hbox{ and }$$ 
	$$ b = P_2 (e) (b) + P_2 (v) (b) + \sum_{k=1}^2 P_1(e) P_1(v_k) (b) = P_2 (e) (b) \in \mathbb{C} e,$$ which proves that $a$ and $b$ are linearly dependent.\smallskip
	
	\noindent \emph{Case 2:} $\mathbf{m=2}$. That is, the tripotents $v, e_1,$ and $e_2$ are all minimal and mutually orthogonal. Working on the $10$-dimensional spin factor $C_2(e)$ and the elements $P_2(e) (a)$ and $P_2(e)(b)$, a new application of Remark~\ref{rem: truncation_Peirce} and Theorem~\ref{spin factor}  allows us to deduce that $P_2(e) (a)$ and $P_2(e)(b)$ are linearly dependent. There is no loss of generality in assuming that $P_2(e) (a) \neq 0$ and $P_2(e) (b) = \alpha P_2(e) (a)$ for some $\alpha\in \mathbb{C}\setminus \{1\}$. In particular $P_2(e_k) (a) = (1-\alpha)^{-1} \lambda_k e_k\neq 0$.\smallskip
	
	We claim that \begin{equation}\label{eq Peirce 1 vanish b} P_1 (v) P_1 (e_k) (a) = P_1 (v) P_1 (e_k) (b) = 0, \hbox{ for all } k=1,2.
	\end{equation} Namely, since $a-b = P_2(e) (a-b)$, we deduce that $P_1(e) (a) = P_1(e)(b)$. If, contrary to what is claimed, $P_1 (v) P_1 (e_k) (a) = P_1 (v) P_1 (e_k) (b) \neq  0$ for some $k\in \{1,2\}$, as before, we consider the $10$-dimensional spin factor $C_2(e_k+v)$, Remark~\ref{rem: truncation_Peirce} and Theorem~\ref{spin factor} to deduce that $P_2 (e_k+v) (a)$ and $P_2 (e_k+v) (b)$ are linearly dependent. Then there exists $\beta\in \mathbb{C}$ such that $P_2 (e_k+v) (a) = \beta P_2 (e_k+v) (b)$ or $ \beta P_2 (e_k+v) (a) = P_2 (e_k+v) (b)$. We only prove the first case; the proof for the second case is analogous. The previous conclusions lead to 
	$$\begin{aligned}
		0\neq P_1 (v) P_1 (e_k) (a) &= P_1 (v) P_1 (e_k)  P_2 (e_k+v) (a) = \beta P_1 (v) P_1 (e_k)  P_2 (e_k+v) (b) \\ &= \beta P_1 (v) P_1 (e_k) (b) =  \beta P_1 (v) P_1 (e_k) (a), 
	\end{aligned} $$ which implies that $\beta =1$. Therefore $$0\neq P_2(e_k)(a)= P_2(e_k) P_2 (e_k+v) (a) = \beta P_2(e_k) P_2 (e_k+v) (b) = P_2(e_k) (b).$$ On the other hand, the identity $$\begin{aligned}
		0\neq P_2(e_k) (b)  &= P_2(e_k) P_2(e) (b) = \alpha P_2(e_k) P_2(e) (a) = \alpha P_2(e_k) (a) \\ &= \alpha P_2(e_k) P_2 (e_k+v) (a) = \alpha \beta P_2(e_k) P_2 (e_k+v) (b)=  \alpha P_2(e_k) (b),
	\end{aligned}$$ implies that $\alpha =1$, which is impossible. This concludes the proof of \eqref{eq Peirce 1 vanish b}.\smallskip
	
	Finally, by mixing \eqref{eq Peirce 2 of v vanishes} with the conclusions we have just obtained in this second case we get $$ a = P_2 (e) (a) + P_2 (v) (a) + \sum_{k=1}^2 P_1(e_k) P_1(v) (a) = P_2 (e) (a), \hbox{ and }$$ 
	$$ b = P_2 (e) (b) + P_2 (v) (b) + \sum_{k=1}^2 P_1(e_k) P_1(v) (b) = P_2 (e) (b) = \alpha  P_2 (e) (a)=\alpha a.$$
\end{proof}

In the case of type 5 Cartan factors, the characterisation of linear dependence in terms of truncations will require an additional auxiliary result. 

\begin{proposition}\label{E2} Let $E$ be an atomic JBW$^*$-triple and let $e \in E$ be a complete tripotent. If $a, b \in E$ satisfy $\{a\}_{\precsim_t}^{-} \bigcap\{b\}_{\precsim_t}^{-}=\{0\}$ and $a-b \in E_2(e)$, then $a, b \in E_2(e)$.
\end{proposition}

\begin{proof} Let $v$ be a minimal tripotent in $E_1(e)$ (i.e. $\{v,E_1(e),v\} = \mathbb{C} v$). The completeness of $e$ in $E$ implies that $v$ is minimal in $E$. Namely, by combining that $e$ is a complete tripotent with the Peirce rules we get $$ \{v,E,v\} = \{v,E_1(e)\oplus E_2(e),v\} = \{v,E_1(e),v\} = \mathbb{C} v,$$ which proves that $v$ is minimal in $E$.\smallskip 
	
	Note that, since $v\in E_1(e)$, the projections $P_i(e)$ and $P_k(v)$ commute for all $i,k\in\{0,1,2\}$ (cf. \cite[$(1.9)$ and $(1.10$)]{Horn_predual_1987}). By hypotheses we have $$P_2(v)(a-b) = P_2(v) P_2(e) (a-b) = P_2(e) P_2(v) (a-b) \in \mathbb{C} P_2(e) (v)= \{0\}.$$ Corollary~\ref{c linear dependence for extreme point} proves that $P_2(v)(a) = P_2(v)(b) = 0$.\smallskip 
	
	Finally, since $E_1(e)$ must be also an atomic JBW$^*$-triple, the conclusion in the previous paragraph leads to $$P_1(e)(a) = P_1(e)(b) = 0,\hbox{ and so } a, b \in E_2(e).$$
\end{proof}

\begin{corollary}\label{type 5}
	Let $C$ be a type $5$ Cartan factor and let $a, b \in C$ be  non-zero elements with $a\neq b$. Then $\{a\}_{\precsim_t}^{-} \bigcap \{b\}_{\precsim_t}^{-}= \{0\}$ if and only if $a$ and $b$ are linearly dependent.
\end{corollary}

\begin{proof}$(\Rightarrow)$ Type $5$ Cartan factors have rank $2$ (see \cite[Table 1 in page 210]{Kaup_real_1997}). We can therefore write $a-b = \lambda_1 e_1 + \lambda_2 e_2 \in C_2(e_1+e_2)$, where $e_1$ and $e_2$ are minimal tripotents in $C.$ Since $e_1+e_2$ is a complete tripotent in $C$, Proposition~\ref{E2} proves that $a, b \in C_2(e_1+e_2)$. Since $C_2(e_1+e_2)$ is an $8$-dimensional spin factor (see \cite[Table 1 in page 210]{Kaup_real_1997}), Theorem~\ref{spin factor} implies that $a$ and $b$ are linearly dependent.\smallskip
	
	The implication $(\Leftarrow)$ is a consequence of Lemma~\ref{l sufficient from linear dependence}.
\end{proof}

\subsection{Cartan factors of type 3}\label{subsec type 3}\ 

This subsection is devoted to studying the relationships between linear dependence and truncations for elements in Cartan factors of type 3. Keeping the notation employed in previous sections, along this subsection the symbols $B(H)_{sym}$ will stand for the type 3 Cartan factor of all operators $x\in B(H)$ satisfying $x^t = j x^* j = x$, where $j$ is a fixed conjugation on the complex Hilbert space $H$.\smallskip

Before dealing with our main goal we state a new technical result. 

\begin{lemma}\label{l orthogonality for min trip in type 3} Let $C = B(H)_{\text{sym}}$ be a type 3 Cartan factor, where $H$ is a complex Hilbert space. Let $e$ and $v$ be minimal tripotents in $C$. Then the following statements are equivalent:
	\begin{enumerate}[$(a)$]
		\item $e$ and $v$ are orthogonal.
		\item $\{e,v,e\}=0\Leftrightarrow P_2 (e) (v) = 0\Leftrightarrow \varphi_e (v) =0$, where $\varphi_e$ is the unique pure atom of $C$ supported at $e$.
		%\item $\{v,e,v\}=0\Leftrightarrow P_2 (v) (e) = 0\Leftrightarrow \varphi_v (e) =0$, where $\varphi_v$ is the unique pure atom of $C$ supported at $v$.
	\end{enumerate}
\end{lemma}

\begin{proof} Clearly $(a)\Rightarrow (b)$ because $P_2 (e) (x) = Q(e)^2 (x) = \varphi_e (x) e.$ \smallskip
	
	Suppose now that $(b)$ holds. It is well known that in this setting there exist norm-one elements $\xi,\eta\in H$ such that $e = j(\xi)\otimes \xi$ and $v = j(\eta)\otimes \eta$. The condition $0=\{e,v,e\} = e v^* e = \langle \eta |\xi\rangle^2 e$ implies that $\langle \eta |\xi\rangle=0,$ and consequently $e$ is orthogonal to $v$. We have therefore shown that $(a)\Leftrightarrow (b)$. 
\end{proof}

The equivalence stated in the previous lemma does not hold for all Cartan factors. For example, $e = \left(\begin{matrix} 1 & 0 \\
	0 & 0 \end{matrix}\right)$, and $v = \left(\begin{matrix} 0 & 1 \\
	0 & 0 \end{matrix}\right)$ are not orthogonal in $M_2 (\mathbb{C})$ but $\{e,v,e\} =0$.\smallskip

We can now conclude our study of linear dependence of pairs of elements $a$ and $b$ in a type 3 Cartan factor when $a-b$ has finite rank. 

\begin{theorem}\label{finite type 3} Let $H$ be a complex Hilbert space with $\dim(H) \geq 2$ and let $C = B(H)_{\text{sym}}$. Suppose $a, b \in C$ are non-zero elements such that $a- b$ is a non-zero element with finite rank. Then, the following statements hold:
	\begin{enumerate}[$(a)$]
		\item Assume that  $a-b$ is a scalar multiple of a minimal tripotent $e$ in $C$. Then $\{a\}_{\precsim_t}^{-} \bigcap \{b\}_{\precsim_t}^{-}= \{0\}$ if and only if
		$$ a = \alpha^a e + P_1(e)(a) \qquad \text{and} \qquad b = \alpha^b e + P_1(e)(a), $$
		with $\alpha^{a}\neq \alpha^{b}$ in $\mathbb{C}$.
		\item Assume that  $a-b$ can be written in the form $\displaystyle a-b = \sum_{j=1}^m \lambda_j e_j$ {\rm(}$2 \le m\in \mathbb{N}${\rm)}, where $e_1,\ldots, e_m$ are mutually orthogonal minimal tripotents in $C$ and $\lambda_j>0$ for all $j$. Then $\{a\}_{\precsim_t}^{-} \bigcap \{b\}_{\precsim_t}^{-}= \{0\}$ if and only if $a$ and $b$ are linearly dependent.
	\end{enumerate}
\end{theorem}

\begin{proof} Note that if dim$(H)=2$, the Cartan factor $C$ is a 3-dimensional spin factor, and hence the desired conclusion follows from Theorem~\ref{spin factor}. We can therefore assume that dim$(H)\geq 3$.\smallskip
	
	\noindent$(a)$ Assume that $a-b = \lambda e$ for some $\lambda \in \mathbb{C}\setminus\{0\}$ and a minimal tripotent $e\in C$.\smallskip 
	
	\noindent$(\Rightarrow)$ Since $P_0(e) (a-b) =0$, Lemma~\ref{p0} implies that $P_0(e) (a)$ and $P_0(e) (b)$ are both zero. By assumptions, $P_1(e) (a-b)=0$. The rest follows from the minimality of $e$ and the fact that $a\neq b$.\smallskip
	
	\noindent$(\Leftarrow)$ Suppose now that $ a = \alpha^a e + P_1(e)(a)$, and $b = \alpha^b e + P_1(e)(a),$ with $\alpha^{a}\neq \alpha^{b}$ in $\mathbb{C}\setminus\{0\}$. Take $\varphi_v\in \partial_{e}(B_{C_*})$ (supported at a minimal tripotent $v$ in $C$) such that $\varphi_v(a)= \varphi_v(b)$. Then $0=\varphi_v (a-b) = (\alpha^{a}-\alpha^{b})\varphi_v (e) =0,$ and thus $\varphi_v (e)=0$ (equivalently, $P_2(v)(e)=0$). Lemma~\ref{l orthogonality for min trip in type 3} assures that $e$ and $v$ are orthogonal. In particular, $C_2 (v)\subseteq C_0(e)$, and consequently, $$\varphi_v(a) v = P_2(v) (a) = \alpha^a P_2(v) (e) + P_2(v) P_1(e)(a) =0,$$ and similarly, $\varphi_v (b) =0.$ The arbitrariness of $\varphi_v\in \partial_{e}(B_{C_*})$ with $\varphi_v(a-b)=0$ implies, via  Corollary~\ref{c linear dependence for extreme point}, that $\{a\}_{\precsim_t}^{-} \bigcap \{b\}_{\precsim_t}^{-}= \{0\}$. \smallskip
	
	\noindent $(b)$ $(\Rightarrow)$ If $m = \dim(H)$, $e = r(a-b) = e_1+\ldots+e_m$ is unitary in $C$, and hence $a,b\in C_2(e)$. Observe that $P_2 (e_k) (a-b) = \lambda_k e_k\neq 0$ for all $1\leq k\leq m$, and for all $i\neq k$, $C_2(e_i+e_k)$ is a $3$-dimensional spin factor, with $P_2(e_i+e_k) (a-b) = \lambda_i e_i + \lambda_k e_k\neq 0$. Theorem~\ref{spin factor} implies that $P_2(e_i+e_k) (a)$ and $P_2(e_i+e_k) (b)$ are linearly dependent for $i\neq k$ in $\{1,\ldots,m\}$. Lemma~\ref{l techinal proof of Linear dependence via Peirce-2 subsapces} can be now applied to deduce that $a$ and $b$ are linearly dependent.\smallskip

	If $m < \dim(H)$, we can find a maximal family of mutually orthogonal minimal tripotents in $C$ of the form $\{e_1,\ldots, e_m\}\cup \{ e_{j}, j\in \Gamma\}.$ We shall write $\displaystyle e_0=\sum_{k\in \Gamma} e_k\in C$. Observe that $e_0$ is a non-zero tripotent which is orthogonal to $e$ and $e+e_0$ is unitary in $C$. \smallskip
	
	Since $e$ is the range tripotent of $a-b$, Lemma~\ref{p0} guarantees that \begin{equation}\label{eq Peirce 0 vanish for a and b} P_0(e) (a) = P_2 (e_0) (a)= P_0(e) (b) =P_2 (e_0) (b)=0.
	\end{equation}
	
	On the other hand, an application of Lemma~\ref{inner ideal} (see also Remark~\ref{rem: truncation_Peirce}) to $I= C_2(e),$ combined with the conclusion in the case $m = \hbox{dim}(H)$, implies that \begin{equation}\label{eq Ps2 a an d b are linearly dep} \hbox{$P_2(e)(a)$ and $P_2(e)(b)$ are linearly dependent.}
	\end{equation}  
	
	Next, we claim that \begin{equation}\label{eq vanishing on the Peirce1 subspaces} P_1 (e_i) P_1(e_k) (a) =P_1 (e_i) P_1(e_k) (b) =0, \hbox{ for all } i\in\{1,\ldots,m\} \hbox{ and } k\in \Gamma.
	\end{equation} To prove the claim, let us fix $i_1, i_2\in\{1,\ldots,m\}$ and $k\in \Gamma$. Arguing by contradiction we assume that $P_1(e_{i_1})P_1 (e_k) (a)\neq 0$.\smallskip 
	
Set $A=  P_2(e_{i_1}+e_{i_2}+e_k)(a)$ and $B= P_2(e_{i_1}+e_{i_2}+e_k) (b)$. By the assumption in the previous paragraph, $0 \neq  P_1(e_{i_1})P_1 (e_k) (a) = P_1(e_{i_1})P_1 (e_k) P_2 (e_{i_1} +e_k) (a) =  P_1(e_{i_1})P_1 (e_k) (A)$, and thus, the element $A$ is not zero. Up to an appropriate representation, the Peirce $2$-subspace $C_2 (e_{i_1}+e_{i_2}+e_k),$ which is a $6$-dimensional type 3 Cartan factor, identifies with the JB$^*$-triple $S_3$ of all $3\times 3$ complex symmetric matrices (cf. \cite[Proposition 5.8]{Kaup_real_1997}). According to this representation, together with the assumptions in $(b)$ and the conclusions in \eqref{eq Peirce 0 vanish for a and b} and \eqref{eq Ps2 a an d b are linearly dep}, the elements $A$ and $B$ are represented in the form 
	\begin{equation*}
		A = \begin{pmatrix}
			\alpha & 0 & \gamma \\
			0 & \beta & \delta \\
			\gamma & \delta & 0
		\end{pmatrix} \hbox{ and } 	B = \begin{pmatrix}
			t\alpha & 0 & \gamma \\
			0 & t\beta & \delta \\
			\gamma & \delta & 0
		\end{pmatrix}, \ 
	\end{equation*} where all the elements in the matrices are complex numbers, $(1-t) \alpha =\lambda_{i_1} \neq 0$ and $(1-t) \beta =\lambda_{i_2} \neq 0,$ and $\gamma\neq 0$ because we assumed that $P_1(e_{i_1}) P_1 (e_k) (a)\neq 0$. Consequently, $\alpha$ and $\beta$ are both non-zero.\smallskip
	
	Now, having in mind that $C_2 (e_{i_1}+e_{i_2}+e_k)$ is an inner ideal of $C$, Lemma~\ref{inner ideal} and the hypotheses imply that $\{A\}_{\precsim_t,S_3}^{-} \bigcap \{B\}_{\precsim_t,S_3}^{-} =\{0\}.$\smallskip 
	
	Set now \begin{equation}\label{eq definition and equations of X}
		X \equiv \begin{pmatrix}
			0 & 0 & r \\
			0 & 0 & s \\
			r & s & 0
		\end{pmatrix}, \hbox{ with } r,s\in \mathbb{C} \hbox{ satisfying }  \left\{\begin{aligned}
			\bar{\alpha} r^{2} + \bar{\beta} s^{2} &= 0, \\
			(r,s)\neq (0&,0),\\
			|r|^{2} + |s|^{2} &= \bar{\gamma}r + \bar{\delta}s.
		\end{aligned}\right. 
	\end{equation}
	
	It is not hard to check that $\frac{1}{\sqrt{|r|^{2} + |s|^{2}}} X$ is a tripotent in $S_3$, and thus
	\begin{align*} \{X,X,X\} &= {X} X^* {X} = (|r|^{2} + |s|^{2}) X \\ %=
		%\begin{pmatrix}
		%	0 & 0 & r \\
		%		0 & 0 & s \\
		%		r & s & 0
		%	\end{pmatrix}
	%	\begin{pmatrix}
		%		0 & 0 & \bar{r} \\
		%		0 & 0 & \bar{s} \\
		%		\bar{r} & \bar{s} & 0
		%	\end{pmatrix}
	%	\begin{pmatrix}
		%		0 & 0 & r \\
		%		0 & 0 & s \\
		%		r & s & 0
		%	\end{pmatrix} 
	%= \begin{pmatrix}
		%	|r|^{2} & r\bar{s} & 0 \\
		%	s\bar{r} & |s|^{2} & 0 \\
		%	0 & 0 & |r|^{2} + |s|^{2}
		%\end{pmatrix}
		%\begin{pmatrix}
		%	0 & 0 & r \\
		%	0 & 0 & s \\
		%	r & s & 0
		%\end{pmatrix} 
		%\\&
		&= \begin{pmatrix}
			0 & 0 & r(|r|^{2} + |s|^{2}) \\
			0 & 0 & s(|r|^{2} + |s|^{2}) \\
			r(|r|^{2} + |s|^{2}) & s(|r|^{2} + |s|^{2}) & 0
		\end{pmatrix}. 
		%\\&
		%= (\bar{\gamma}r + \bar{\delta}s) \cdot  {X}.
	\end{align*}
	
	On the other hand, examining the equations in \eqref{eq definition and equations of X}, we get
	\begin{equation*}\label{eq X B* X}
		\begin{aligned}
			\{X,B,X\} &= X B^* X= \begin{pmatrix}
				0 & 0 & r^{2}\bar{\gamma} + rs\bar{\delta} \\
				0 & 0 & rs\bar{\gamma} + s^{2}\bar{\delta} \\
				r^{2}\bar{\gamma} + rs\bar{\delta} & rs\bar{\gamma} + s^{2}\bar{\delta} & \bar{t}(r^{2}\bar{\alpha} + s^{2}\bar{\beta})
			\end{pmatrix} \\
			&= \begin{pmatrix}
				0 & 0 & r(|r|^{2} + |s|^{2}) \\
				0 & 0 & s(|r|^{2} + |s|^{2}) \\
				r(|r|^{2} + |s|^{2}) & s(|r|^{2} + |s|^{2}) & 0
			\end{pmatrix} = \{X, X, X\}.
		\end{aligned}	
	\end{equation*} A very similar, or even simpler, argument shows that $\{X,A,X\} = \{X,X,X\}.$ We have therefore shown that $X\in \{A\}_{\precsim_t,S_3}^{-} \bigcap \{B\}_{\precsim_t,S_3}^{-}.$\smallskip
	
	Next, we construct a non-zero matrix $X$ that satisfies the equations in \eqref{eq definition and equations of X}. That is, we need a non-zero solution $(r,s)$ to the equations:
	\begin{equation}\label{eq cool equations}
		\begin{cases}
			\bar{\alpha}r^{2} + \bar{\beta}s^{2} = 0, \\
			|r|^{2} + |s|^{2} = \bar{\gamma}r + \bar{\delta}s.
		\end{cases}
	\end{equation}
	
	Observe that since $\alpha $ and $\beta$ are both non-zero, $r=0\Leftrightarrow s=0.$ Assume next that $r$ and $s$ are both non-zero, and hence we can write $r = z  s$ for some parameter $z \in \mathbb{C}\setminus\{0\}$. The first equation is equivalent to 
	\begin{equation*}
		\bar{\alpha}z^{2}s^{2} + \bar{\beta}s^{2} = (\bar{\alpha}z^{2} + \bar{\beta})s^{2} = 0 \Leftrightarrow  
		z^{2} = -\frac{\bar{\beta}}{\bar{\alpha}}.
	\end{equation*} The second equation changes to 
	\begin{equation*}
		|z|^{2}|s|^{2} + |s|^{2} = \bar{\gamma}zs + \bar{\delta}s \Leftrightarrow
		\overline{s}(|z|^{2} + 1) = \bar{\gamma}z + \bar{\delta} \Leftrightarrow s = \frac{\gamma\bar{z} + {\delta}}{1 + |z|^{2}}
	\end{equation*} Therefore, the solutions to \eqref{eq cool equations} are the following: $$ r=s=0, \hbox{ or } r= z s, \ s = \frac{\gamma\bar{z} + {\delta}}{1 + |z|^{2}}, \hbox{ and } z^{2} = -\frac{\bar{\beta}}{\bar{\alpha}}.$$ Note that we have two possible solutions for $z^{2} = -\frac{\bar{\beta}}{\bar{\alpha}}$, and hence one of them, let us say $z_0$ must satisfy $\gamma\bar{z_0} + {\delta}\neq 0$ (recall that $\gamma,z_0\neq 0$). This particular value of $z_0$ gives $r,s\neq 0$, equivalently $X\neq 0$. We have therefore shown the existence of $0\neq X \in \{A\}_{\precsim_t,S_3}^{-} \bigcap \{B\}_{\precsim_t,S_3}^{-}= \{0\},$ which is impossible. This finishes the proof of \eqref{eq vanishing on the Peirce1 subspaces}.\smallskip
	
	To conclude the proof, for each finite subset $F\subset\Gamma$, we set $\displaystyle e_{_F} = \sum_{k\in F} e_k\leq e_0$. By observing that $$P_1(e) = \sum_{1\leq i\leq m} P_1 (e_i) P_0(e-e_i),\  P_1(e_{_F}) = \sum_{k\in F} P_1 (e_k) P_0(e_{_F}-e_k),$$ $$\hbox{ and } P_1(e_0) = P_1 (e_{_F}) P_0(e_0-e_{_F}) + P_0 (e_{_F}) P_1(e_0-e_{_F}),$$ where all involved Peirce projections commute (see, for example, \cite[$(1.9)$ and $(1.10)$] {Horn_predual_1987}), we easily deduce from \eqref{eq vanishing on the Peirce1 subspaces} that $P_1(e) P_1 (e_{_F}) (a)=0,$ and thus, by \eqref{eq Peirce 0 vanish for a and b}, we arrive at $$\begin{aligned}
		P_1 (e) (a) &= P_1(e) \Big(P_0(e_0)+P_1(e_0)+ P_2(e_0) \Big)  (a) \\
		&= P_1(e)\Big( P_2(e)+ P_1(e_0)+ P_0(e) \Big)  (a)  = P_1(e) P_1 (e_0) (a)\\
		&= P_1(e) P_0 (e_{_F}) P_1(e_0-e_{_F}) (a).
	\end{aligned}$$ Note that for each finite subset $F\subset \Gamma$ we have $P_0 (e_{_F}) = Id_{C} - 2 L(e_{_F},e_{_F}) + Q(e_{_F})^2 $  and $P_1 (e_0-e_{_F}) =  2 L(e_0-e_{_F},e_0-e_{_F}) - 2 Q(e_0 - e_{_F})^2$. It is well known that the net $(e_{_F})_{F}$ converges in the strong$^*$-topology of $C$ to the tripotent $e_0$. Therefore, the joint strong$^*$-continuity of the triple product of $C$ on bounded sets (cf. \cite[Theorem 9]{PeRodPLMS20}) implies that $$ P_1 (e)(a) =s^*\hbox{-}\lim_{_F} P_1(e) P_0 (e_{_F}) P_1(e_0-e_{_F}) (a) = P_1(e) P_0 (e_{0}) P_1(0) (a) =0.$$ This assures that $P_1 (e)(a) = P_1 (e)(b) =0$, and thus $a = P_2 (e)(a)$ and $b= P_2 (e)(b)$ are linearly dependent by what we proved in \eqref{eq Ps2 a an d b are linearly dep}.\smallskip
	
	As in previous cases, the implication $(\Leftarrow)$ is a consequence of Lemma~\ref{l sufficient from linear dependence}.
\end{proof}

In our next result we extend the conclusions in Theorem~\ref{finite type 3} to general elements. 

\begin{theorem}\label{type 3}
	Let $H$ be a complex Hilbert space with $\dim(H) \geq 2$ and let $C = B(H)_{\text{sym}}$. Suppose $a, b \in C$ are non-zero elements with $a\neq b$. Then, one of the following statements holds:
	\begin{enumerate}[$(a)$]
		\item The element $a-b$ is a scalar multiple of a minimal tripotent $e$ in $C$. Then $\{a\}_{\precsim_t}^{-} \bigcap \{b\}_{\precsim_t}^{-}=\{0\}$ if and only if
		$$ a = \alpha^a e + P_1(e)(a) \qquad \text{and} \qquad b = \alpha^b e + P_1(e)(a), $$
		with $\alpha^{a}\neq \alpha^{b}$ in $\mathbb{C}$.
		\item The element $a-b$ is not a scalar multiple of a minimal tripotent in $C$. Then $\{a\}_{\precsim_t}^{-} \bigcap \{b\}_{\precsim_t}^{-}=\{0\}$ if and only if $a$ and $b$ are linearly dependent.
	\end{enumerate}
\end{theorem}

\begin{proof} The statement in $(a)$ is proved in Theorem~\ref{finite type 3}$(a)$.\smallskip
	
	\noindent$(b)$ Assume that $a-b$ is not a scalar multiple of a minimal tripotent in $C$. We can clearly assume that $H$ is infinite dimensional, otherwise the conclusion follows from Theorem~\ref{finite type 3}$(b)$.\smallskip 
	
	\noindent $(\Rightarrow)$ Let us make a general observation. An element $x$ in $C$ is not a scalar multiple of a minimal tripotent in $C$ if and only if its image as operator in $B(H)$ has dimension $\geq 2$. We can therefore find unitary orthogonal elements $\eta_1 = (a-b)(\zeta_1)$ and $\eta_2 = (a-b)(\zeta_2)$ in $H$, where $\zeta_j\in H$. Let  $\{\xi_1,\xi_2,\xi_3,\xi_4\}\cup\{\xi_k:k\in \Gamma\}$ be an orthonormal basis of $H$ such that $j(\eta_j),\zeta_j\in \hbox{span} \{\xi_1,\xi_2,\xi_3,\xi_4\}$ for all $j=1,2$. Set $e_k = j(\xi_k)\otimes \xi_k\in C$ for all $k\in \{1,2,3,4\}\cup\Gamma$. Clearly $e_k$ is a minimal tripotent in $C$ for all $k$, and given a finite subset $F\subset \Gamma$, the tripotent $\displaystyle e_{_F} =e_1+e_2+e_3+e_4+\sum_{k\in F} e_k$ has finite-rank and $P_2 (e_{_F}) (a-b)$ cannot be a scalar multiple of a minimal tripotent in $C_2 (e_{_F})$ by construction. When the collection of all finite subsets of $\Gamma$ is ordered by inclusion, the net $(e_{_F})_{_F}$ converges to a unitary tripotent in $C$ in the strong$^*$-topology of $C$ $\Big($its limit is actually $u=\displaystyle\sum_{k\in \Gamma\cup\{1,2,3,4\}} e_k\Big)$.\smallskip
	
	Clearly, there exists a finite subset $F_0\subseteq \Gamma$ satisfying that $P_2 (e_{_F}) (a-b),$ $P_2 (e_{_F}) (a),$ and $P_2 (e_{_F}) (b)$ are all non-zero elements in $C_2 (e_{_F})$ for all finite subsets $F\subset \Gamma$ with $F_0\subseteq F$. Lemma~\ref{inner ideal} proves that $$\{P_2(e_{_F})(a)\}_{\precsim_t, C_2(e_{_F}) }^{-}\bigcap \{P_2(e_{_F})(b)\}_{\precsim_t, C_2(e_{_F})}^{-}
	\subseteq \{a\}_{\precsim_t,C}^{-}\bigcap \{b\}_{\precsim_t,C}^{-} = \{0\},$$ and hence, both intersections reduce to $\{0\}$ for all finite subsets $F\subset \Gamma$ with $F_0\subseteq F$, by the assumptions. Since, for each $F$ as above, the Peirce subspace $C_2(e_{_F})$ is a finite dimensional Cartan factor of type $3$, and the element $P_2 (e_{_F}) (a-b)$ is not a scalar multiple of a minimal tripotent in $C_2(e_{_F})$, the hypotheses in Theorem~\ref{finite type 3}$(b)$ are all satisfied. The cited result thus guarantees the existence of a non-zero complex number $\alpha_F$, depending on the set $F$, such that $$ P_2(e_{_F})(b) = \alpha_{_F} P_2(e_{_F})(a).$$ We shall next show that $\alpha_{_F}$ does not depend on $F$. Namely, given two finite subsets $F_1,F_2\subseteq \Gamma$ with $F_1,F_2\supseteq F_0,$ it follows from the previous conclusions that $$\begin{aligned}
		\alpha_{_{F_k}} P_2(e_{_{F_k}})(a) &=  P_2(e_{_{F_k}})(b) =  P_2(e_{_{F_k}}) P_2(e_{_{F_1\cup F_2}}) (b) \\
		&= P_2(e_{_{F_k}}) ( \alpha_{_{F_1\cup F_2}} P_2(e_{_{F_1\cup F_2}}) (a) ) = \alpha_{_{F_1\cup F_2}} P_2(e_{_{F_k}})(a) \ \ (k=1,2),
	\end{aligned}$$ which gives $\alpha_{_{F_1}}= \alpha_{_{F_1\cup F_2}} = \alpha_{_{F_2}}$, as desired. Therefore, there exists a non-zero constant $\alpha$ satisfying $ P_2(e_{_F})(b) = \alpha P_2(e_{_F})(a),$ for all finite subset $F\subseteq \Gamma$ with $F_0\subseteq F$. It follows from the joint strong$^*$-continuity of the triple product of $C$ on bounded sets (cf. \cite[Theorem 9]{PeRodPLMS20}) that $$\begin{aligned}
		b &=P_2(u)(b) =\hbox{s$^*$-}\lim_{F} Q(e_{_F})^2(b) =\hbox{s$^*$-}\lim_{F} P_2(e_{_F})(b) \\ &=\alpha \ \hbox{s$^*$-}\lim_{F} P_2(e_{_F})(a) =\alpha P_2(u) (a) = \alpha a .
	\end{aligned} $$ 
	
	For the ``if'' implication see  Lemma~\ref{l sufficient from linear dependence}.
\end{proof}

Combining the results in subsections \ref{subsec:type 1}--\ref{subsec type 3} we obtain the following conclusion.

\begin{corollary}\label{c linear dependence for scalar multiples}
	Let $E$ be a Cartan factor and let $a, b \in E$ be non-zero elements with $a\neq b$. Suppose, additionally that $a$ and $b$ are scalar multiples of minimal tripotents. Then $\{a\}_{\precsim_t}^{-}\bigcap \{b\}_{\precsim_t}^{-}  = \{0\}$ if and only if $a$ and $b$ are linearly dependent.
\end{corollary}

Surprisingly, the conclusion in the above corollary does not hold if the Cartan factor is replaced with an atomic JBW$^*$-triple which is not a factor. Namely, suppose $E = E_1\oplus^{\infty} E_2$ is the orthogonal sum of two non-zero atomic JBW$^*$-triples. Observe that if $e_1$ and $e_2$ are two minimal tripotents in $E_1$ and $E_2$, respectively, the sets $ \{e_1\}_{\precsim_t}^{-}\subseteq E_1$ and $\{e_2\}_{\precsim_t}^{-} \subseteq E_2$ are orthogonal, and hence $ \{e_1\}_{\precsim_t}^{-}\bigcap \{e_2\}_{\precsim_t}^{-}  = \{0\}$. However, $e_1$ and $e_2$ are linearly independent.\smallskip  

Fortunately for our purposes, the sets of upper bounds for the relation $\precsim_t$ can be employed to characterise the linear dependence of scalar multiples of minimal tripotents in an arbitrary JB$^*$-triple.

\begin{proposition}\label{linear dependence scalar multiples of minimal tripotents}
	Let $E$ be a JB$^*$-triple, and suppose that $a$ and $b$ are non-zero scalar multiples of minimal tripotents with $a \neq b$. Then $\{a\}_{\precsim_t}^+ \cap \{b\}_{\precsim_t}^+ = \emptyset$ if and only if $a$ and $b$ are linearly dependent.
\end{proposition}

\begin{proof} For the ``if'' implication, suppose that there exist non-zero complex numbers $\alpha, \beta$ with $\alpha\neq \beta$ and a minimal tripotent $e$ such that $a=\alpha e$ and $b=\beta e$. By Remark~\ref{r characterization of being a truncation in terms of q-annihilators} we have $$\{a\}_{\precsim_t}^+ = \{x\in E: P_2(e) (x) = \alpha e \}, \hbox{ and } \{b\}_{\precsim_t}^+ = \{x\in E: P_2(e) (x) = \beta e \},$$ and thus $\{a\}_{\precsim_t}^+ \cap \{b\}_{\precsim_t}^+ = \emptyset$.\smallskip
	
	To see the ``only if'' implication, suppose that $\{a\}_{\precsim_t}^{+}\bigcap \{b\}_{\precsim_t}^{+}  = \emptyset$. By assumptions, there exist two minimal tripotents $e$ and $v$ and complex numbers $\alpha,\beta$ such that $a=\alpha e,$ $b=\beta v$ and $\alpha,\beta\neq 0$. Note that $a$ and $b$ are linearly dependent if and only if $e$ and $v$ are. Let $\varphi_e$ and $\varphi_v$ be the pure atoms of $E^*$ supported at $e$ and $v$, respectively. Since $P_2(e) (x) =Q(e)^2(x) = \varphi_e (x) e$ and $P_2(v) (x) =Q(v)^2(x) = \varphi_v (x) v$, for all $x\in E^{**}$, we deduce that $e$ and $v$ are linearly (in)dependent if and only if $\varphi_e$ and $\varphi_v$ are. \smallskip
	
	Arguing by contradiction, we assume that $a$ and $b$ (equivalently, $\varphi_e$ and $\varphi_v$) are linearly independent. Therefore, there exists $z\in E$ satisfying $\varphi_e (z)=0$ and $\varphi_v (z)\neq 0$. Consider the element $x=\alpha e+\frac{\beta-\alpha \varphi_v (e)}{\varphi_v(z)} z$. Since $P_2(e)(x) = \varphi_e (x) e = \alpha e = P_2(e)(a)=a,$ and $P_2(v)(x) = \varphi_v (x) v = \beta v =P_2(v)(b) = b,$ the element $x$ lies in $ \{a\}_{\precsim_t}^{+}\bigcap \{b\}_{\precsim_t}^{+}$, which is impossible.
\end{proof}

\section{A new characterisation of minimal tripotents}\label{sec: characterisation of minimal tripotents}

This section is devoted to characterising scalar multiples of minimal tripotents in JBW$^*$-triples in terms of the maximality of the set of upper bounds for the relation ``being a truncation of''. We first show that the necessary condition does not require the extra hypothesis of being a JBW$^*$-triple. Observe first that an element in a JB$^*$-triple is a non-zero scalar multiple of a minimal tripotent if and only if it is a positive scalar multiple of a minimal tripotent.\smallskip

Given an element $a$ in a JB$^*$-triple $E$, we shall say that the set $\{a\}_{\precsim_t}^{+}$ is maximal among sets of upper bounds of single elements for the relation $\precsim_t$ if $\{a\}_{\precsim_t}^{+}\subseteq \{b\}_{\precsim_t}^{+}$ with $b\in E$ implies that $\{a\}_{\precsim_t}^{+}= \{b\}_{\precsim_t}^{+}$ or $\{b\}_{\precsim_t}^{+}= E.$

\begin{proposition}\label{p necssary for multiple of a minimal tripotent} Let $a$ be an element in a JB$^*$-triple $E$. Suppose $a$ writes as a positive scalar multiple of a minimal tripotent in $E$. Then, the set $\{a\}_{\precsim_t}^{+}$ is maximal among sets of upper bounds of single elements for the relation $\precsim_t$.\end{proposition}

\begin{proof} Suppose, as in the hypotheses, that $a = \lambda e$, with $\lambda\in \mathbb{R}^+$ and $e$ a minimal tripotent in $E$. Let us take $b\in E\backslash \{0\}$ such that $\{a\}_{\precsim_t}^{+}\subseteq \{b\}_{\precsim_t}^{+}$. Observe that $\{a\}_{\precsim_t}^{+} = \lambda e \oplus E_1(e) \oplus E_0(e)$, and $b= \mu e + P_1(e) (b) +  P_0(e) (b)$ for some $\mu \in \mathbb{C}$. It follows that  $\lambda e \oplus E_1(e) \oplus E_0(e)\subseteq  \{b\}_{\precsim_t}^{+}$. Consequently, $$\begin{aligned}\{b,b,b\} &= \{b, \lambda e ,b\}, \ \  
		\{b,b,b\} = \{b, \lambda e +  P_1(e) (b) ,b\},\\ 
		\{b,b,b\} &= \{b, \lambda e +  P_1(e) (b) +  P_0(e)(b), b\},
	\end{aligned}$$	and we deduce that $ 0= \{b, P_1(e) (b),b\} = \{b,P_0(e) (b),b\}$. It follows from Peirce arithmetic that $\{P_0(e)  (b), P_0(e) (b), P_0(e) (b)\}=0$, equivalently, $P_0(e) (b)=0$. Similar arguments combined with the facts $\{b, P_1(e) (b),b\} = 0 = P_0(e) (b)$, lead to $\{P_1(e) (b),P_1(e) (b),P_1(e) (b)\}=0$, or equivalently, $P_1(e) (b)=0$. Therefore, $a\in \{a\}_{\precsim_t}^{+}\subseteq \{b\}_{\precsim_t}^{+}$, and thus $b = \mu e \precsim_t \lambda e = a$, which implies that $\mu^2 \overline{\mu} = \mu^2 \overline{\lambda}$, if $\mu = 0$ we get $\{b\}_{\precsim_t}^{+} = \{0\}_{\precsim_t}^{+} = E$, otherwise, $\mu = \lambda$, $b= \lambda e = a$ and $\{a\}_{\precsim_t}^{+} =\{b\}_{\precsim_t}^{+}.$
\end{proof}

The desired characterisation of positive scalar multiples of minimal tripotents in terms of relation ${\precsim_t}$ is established in the next result.

\begin{theorem}\label{t chracterisation of multiples of minimal tripotents} Let $a$ be a non-zero element in a JBW$^*$-triple $E$. Then the following statements are equivalent:\begin{enumerate}[$(a)$]
		\item $a$ is a positive scalar multiple of a minimal tripotent in $E$.
		\item $\{a\}_{\precsim_t}^{+}$ is maximal among sets of upper bounds of single elements for the relation $\precsim_t$.
	\end{enumerate}  
\end{theorem}

\begin{proof} $(a)\Rightarrow (b)$ is proved in Proposition~\ref{p necssary for multiple of a minimal tripotent}. We shall next show that $(b)\Rightarrow (a)$. Let $r= r(a)$ denote the range tripotent of $a$ in $E$. Since $E$ is a JBW$^*$-triple, $r$ is not minimal in $E$ if and only if there exists another non-zero tripotent $e\in E$ such that $r\gvertneqq e$, equivalently, $e \precsim_t r$ and $e\neq r$ (cf. \cite[Proposition 2.2 and Remark 2.3]{PeraltaStacho2001}). Take $b =Q(e)(a)= \{e,a,e\}\in E.$ Note that $e$ is a projection in $E_2 (r),$ while $a$ is a positive element in $E_2 (r)$ whose range projection is $r$. By the uniqueness of the triple product on $E_2(r)$ (see \cite[Proposition 5.5]{Kaup_riemann_1983}), $b =Q(e)(a)= \{e,a,e\} = 2 (e\circ_r a)\circ_r e- e\circ_r a$ is a positive element in $E_2(r)$ \cite[Proposition 3.3.6]{HancheOlsenStormer1984}. \smallskip
	
As commented in a previous result, $0=b= Q(e) (a)$ if and only if $e\perp a,$ equivalently, $e\circ_r a=0$ in $E_2(r)$ and in $E$ (cf. \cite[4.1.14]{HancheOlsenStormer1984}). However, since the range projection of $a$ in $E_2(r)$ is $r$, we get $e =e\circ_r r = 0$, which is impossible. Therefore, $b\neq 0$. It is also clear that the range tripotent of $b$ in $E$ (which coincides with the range projection of $b$ in $E_2(r)$)	is bounded by $e.$\smallskip
	
We claim that $\{a\}_{\precsim_t}^{+}\subseteq \{b\}_{\precsim_t}^{+}.$ Namely, for each $x\in \{a\}_{\precsim_t}^{+}$, since $r(b)\leq e\leq r$, we have $x = a + P_1 (r)(x) + P_0(r)(x)$. Since $a$ is positive in $E_2(r)$ and $e$ is a projection in $E_2(r)$, the element $b=Q(e)(a)$ is positive in $E_2(e)$, hence $Q(e)(b)=b$ and $P_2(e)(a)=Q(e)Q(e)(a)=Q(e)(b)=b=Q(e)(a)$. Then $$\begin{aligned}
		P_2 (r(b)) (x) &= P_2 (r(b)) \left(a + P_1 (r)(x) + P_0(r)(x)\right) = P_2 (r(b)) P_2(e) (a) \\
		&=  P_2 (r(b)) Q(e) (a) =  P_2 (r(b)) (b) = b.	
	\end{aligned}$$ Therefore $x\in  \{b\}_{\precsim_t}^{+}.$ This finishes the proof of the claim.\smallskip
	
	\noindent Clearly $b\in \{b\}_{\precsim_t}^{+}$, but $b\notin \{a\}_{\precsim_t}^{+}$ since $P_2(r) (b) = b\neq a$, because $r\gvertneqq e$. Therefore $\{a\}_{\precsim_t}^{+} \neq \{b\}_{\precsim_t}^{+}$.\smallskip
	
	Finally, the element $c= Q(r-e) (a)$ is non-zero and orthogonal to $e$, and since $r(b)\leq e$ we have $P_2(r(b))=P_2(r(b))P_2(e)$, hence $P_2 (r(b)) (c) = 0\neq b.$ We therefore deduce that $c\notin \{b\}_{\precsim_t}^{+}$, and thus $\{b\}_{\precsim_t}^{+}\neq E$. 
\end{proof}

\begin{remark} The following example illustrates why the assumption that $E$ is a JBW$^*$-triple is necessary for the implication $(b) \Rightarrow (a)$ in Theorem~\ref{t chracterisation of multiples of minimal tripotents}. Let $f_0$ be an invertible element in $E=C[0,1]$. Suppose $\{f_0\}_{\precsim_t}^{+} \subseteq \{g\}_{\precsim_t}^{+}$ for a function $g\in C[0,1]$. Since $f_0\in \{f_0\}_{\precsim_t}^{+}$, we get $g\precsim_t f_0 \Leftrightarrow g(t)^2 \overline{g(t)} = g(t)^2 \overline{f_0(t)}$ for all $t$. By continuity and connectedness of the domain, we deduce that either $g=f_0$ or $g=0$. These correspond to the alternatives $\{f_0\}_{\precsim_t}^{+} = \{g\}_{\precsim_t}^{+}$ and $\{0\}_{\precsim_t}^{+} = E,$ respectively. Consequently, $\{f_0\}_{\precsim_t}^{+}$ is maximal among the sets of upper bounds of single elements under $\precsim_t$. However, there exists an invertible function $f_0$ that is not even a tripotent. 
\end{remark}

We conclude with a characterisation of minimal tripotents among norm-one elements in terms of truncations. 

\begin{corollary}\label{c t chracterisation of multiples of minimal tripotents} Let $a$ be a norm-one element in a JBW$^*$-triple $E$. Then the following statements are equivalent:\begin{enumerate}[$(a)$]
		\item $a$ is a minimal tripotent in $E$.
		\item $\{a\}_{\precsim_t}^{+}$ is maximal among sets of upper bounds of single elements for the relation $\precsim_t$.
	\end{enumerate}  
\end{corollary}

\section{Additivity of surjective truncation preservers}

This section is devoted to proving that every surjective mapping between atomic JBW$^*$-triples preserving truncations of elements is automatically additive. The proof relies on the characterisation of scalar multiples of minimal tripotents developed in Theorem~\ref{t chracterisation of multiples of minimal tripotents} and the study of linear dependence in terms of truncations presented in section~\ref{sec: linear dependence}. Along this section we shall write $\mathbb{T}$ for the unit sphere of $\mathbb{C}$.    

\begin{lemma}\label{l first properties of surjections preserving truncations} Let $\Delta : E \to F$ be a surjective mapping preserving truncations in both directions between two atomic JBW$^*$-triples. Then the following statements hold:
	\begin{enumerate}[$(a)$]
		\item $\Delta (0) =0$. 
		\item $\Delta(\mathbb{C} \mathcal{U}_{\mathrm{min}}(E)) = \mathbb{C} \mathcal{U}_{\mathrm{min}}(F)$.
		\item For each $e \in \mathcal{U}_{\mathrm{min}}(E)$, we have $\Delta(\mathbb{C} e) = \mathbb{C} \Delta(e) = \mathbb{C} r(\Delta(e))$.
		\item For each $e \in \mathcal{U}_{\mathrm{min}}(E)$, we have $r(\Delta^{-1}(r(\Delta(e)))) \in \mathbb{T} e$.
	\end{enumerate}
\end{lemma}

\begin{proof} Note that by Corollary~\ref{c injectivity is automtic for preserevers of trunc in both directions} $\Delta$ is injective, which combined with the hypothesis implies that $\Delta$ is bijective. \smallskip
	
	$(a)$ Since $\Delta$ is bijective, we can find $a\in E$ satisfying $\Delta(a)=0$. Since $0\precsim_t a$, the assumptions on $\Delta$ guarantee that $\Delta (0) \precsim_t \Delta (a) = 0$, and hence $\Delta (0)=0$.\smallskip
	
	$(b)$ Fix $e\in \mathcal{U}_{\mathrm{min}}(E)$ and $0\neq \lambda\in \mathbb{C}$. Clearly $\Delta (\lambda e)\neq 0$ since $\Delta$ is injective. By hypothesis, $\Delta$ maps sets of upper bounds of single elements in $E$ into sets of upper bounds of single elements in $F$, and clearly preserves the partial order among them given by set inclusion. Theorem~\ref{t chracterisation of multiples of minimal tripotents} implies that $\{\lambda e\}_{\precsim_t}^{+}$ is maximal among sets of upper bounds of single elements for the relation $\precsim_t$ in $E$, and thus the same occurs to $\{\Delta(\lambda e)\}_{\precsim_t}^{+} = \Delta\left(\{\lambda e\}_{\precsim_t}^{+}\right)$.  A new application of Theorem~\ref{t chracterisation of multiples of minimal tripotents} shows that $\Delta(\lambda e)$ is a scalar multiple of a minimal tripotent in $F$. We have thus proved that $\Delta(\mathbb{C} \mathcal{U}_{\mathrm{min}}(E)) \subseteq \mathbb{C} \mathcal{U}_{\mathrm{min}}(F)$. The equality follows by applying the same argument to $\Delta^{-1}$.\smallskip
	
	$(c)$ Let us take $e\in \mathcal{U}_{\mathrm{min}}(E)$ and non-zero complex numbers $\lambda\neq \mu$. We have shown in $(b)$ the existence of $
	\alpha, \beta\in \mathbb{C}\setminus\{0\}$ and minimal tripotents $u$ and $v$ in $F$ such that $\Delta(\lambda e)=\alpha u$ and $\Delta (\mu e)=\beta v.$
	Since, by hypotheses and Proposition~\ref{linear dependence scalar multiples of minimal tripotents}, we have  
	$$\{ \alpha u\}_{\precsim_t}^{+}\bigcap \{\beta v \}_{\precsim_t}^{+}= \{\Delta(\mu e)\}_{\precsim_t}^{+}\bigcap \{\Delta(\lambda e) \}_{\precsim_t}^{+} = \Delta\left( \{\mu e\}_{\precsim_t}^{+}\bigcap \{\lambda e\}_{\precsim_t}^{+} \right)  = \emptyset.$$ A new application of  Proposition~\ref{linear dependence scalar multiples of minimal tripotents} implies that $\Delta(\mu e)$ and $\Delta(\lambda e)$ are linearly dependent. This shows that $\Delta(\mathbb{C} e) \subseteq  \mathbb{C} \Delta(e)$. The equality $\Delta(\mathbb{C} e) = \mathbb{C} \Delta(e)$ follows from the same argument applied to $\Delta^{-1}$. Since $\Delta (e)$ is a scalar multiple of a minimal tripotent in $F$, that minimal tripotent must be necessarily $r(\Delta(e))$, and thus $ \mathbb{C} \Delta(e) = \mathbb{C} r(\Delta(e))$.  \smallskip
	
	$(d)$ Given $e \in \mathcal{U}_{\mathrm{min}}(E)$, the equality $e= \Delta^{-1} (\Delta (e))$ combined with statement $(c),$ applied to $\Delta^{-1}$, shows that $\Delta^{-1} (r(\Delta(e))) = \lambda e$ for a (unique) non-zero complex number $\lambda$. Therefore, $r(\Delta^{-1}(r(\Delta(e)))) = \frac{\lambda}{| \lambda |} e \in \mathbb{T} e$.
\end{proof}

The next corollary is a direct consequence of what we obtained in the previous lemma. 

\begin{corollary}\label{c existence of the bijection fe} Let $\Delta : E \to F$ be a surjective mapping preserving truncations in both directions between two atomic JBW$^*$-triples. Then for each minimal tripotent $e$ in $E$, there exists a bijection $f_e:\mathbb{C}\to \mathbb{C}$ such that $f_e(0) = 0$, $f_e(1) = \|\Delta( e)\|$, and 
	$$\Delta(\lambda e) = f_e(\lambda ) r(\Delta(e)), \hbox{ for all }\lambda \in \mathbb{C}.$$
\end{corollary}

We establish next a key relationship between the bijection $f_e$ given in the previous corollary and the unique pure atom supported at a minimal tripotent $e$.

\begin{proposition}\label{prop key identity fe and vaphie} Let $\Delta : E \to F$ be a surjective mapping preserving truncations in both directions between two atomic JBW$^*$-triples. Then for each $e \in \mathcal{U}_{\mathrm{min}}(E)$ we have \begin{equation}\label{eq Propo ky identity} \varphi_{r(\Delta(e))} \left(\Delta(x)\right) = f_e(\varphi_e(x)), \hbox{ for all } x \in E,
	\end{equation} where $f_e:\mathbb{C}\to \mathbb{C}$ is the bijection given by Corollary~\ref{c existence of the bijection fe} for $e$, and $\varphi_{r(\Delta(e))}$ and $\varphi_e$ are the pure atoms of $F$ and $E$ supported at $r(\Delta(e))$ and $e$, respectively. Furthermore, $\Delta \Big( \ker\left(\varphi_e\right) \Big) = \ker \left(\varphi_{r(\Delta(e))} \right).$ 	 
\end{proposition}

\begin{proof} Corollary~\ref{c injectivity is automtic for preserevers of trunc in both directions} implies that $\Delta$ is bijective. \smallskip
	
	Fix $x \in E$ and set $\alpha = \varphi_e(x) \in \mathbb{C}$. If $\alpha \neq 0$, then $\alpha e\precsim_t x,$ and by hypothesis, $f_e(\alpha) r(\Delta(e))=\Delta(\alpha e) \precsim_t \Delta(x)$, equivalently $$\begin{aligned}
		f_e(\alpha)^2 \overline{f_e(\alpha)}r(\Delta(e)) &= \{f_e(\alpha) r(\Delta(e)),f_e(\alpha) r(\Delta(e)),f_e(\alpha) r(\Delta(e))\} \\
		&= \{f_e(\alpha) r(\Delta(e)), \Delta (x), f_e(\alpha) r(\Delta(e))\}	\\
		&= f_e(\alpha)^2 {Q(r(\Delta(e))) (\Delta(x))}= f_e(\alpha)^2\   \overline{\varphi_{r(\Delta(e))}(\Delta (x))}\ r(\Delta(e)),	
	\end{aligned}$$ which proves the identity in \eqref{eq Propo ky identity} in this case.\smallskip
	
	Suppose now that $\alpha = 0\Leftrightarrow x \in \ker(\varphi_e)$. Arguing by contradiction, we assume that $\beta = \varphi_{r(\Delta(e))}(\Delta(x)) \neq 0$. By applying the previous case to $\Delta^{-1}$, the minimal tripotent $r(\Delta (e))$, and $\Delta(x)$, we obtain 
	$$\begin{aligned}
		\varphi_{r\Big(\Delta^{-1}\big(r(\Delta(e))\big)\Big)} (x) &= \varphi_{r\Big(\Delta^{-1}\big(r(\Delta(e))\big)\Big)} (\Delta^{-1}(\Delta (x))) \\
		&= f_{r(\Delta(e))}\left( \varphi_{r(\Delta(e))}(\Delta(x)) \right) = f_{r(\Delta(e))}(\beta) \neq 0.
	\end{aligned}$$
	On the other hand, we know from Lemma~\ref{l first properties of surjections preserving truncations}$(d)$ that  $r\Big(\Delta^{-1}\big(r(\Delta(e))\big)\Big) =\gamma e,$ for some unitary $\gamma\in \mathbb{C}$. In particular, $\overline{\gamma}\varphi_e = \varphi_{\gamma e} = \varphi_{r\Big(\Delta^{-1}\big(r(\Delta(e))\big)\Big)}.$  This implies that $0=\overline{\gamma}\varphi_e (x) = \varphi_{r\Big(\Delta^{-1}\big(r(\Delta(e))\big)\Big)}(x)$, which is impossible.\smallskip
	
	For the final statement, observe that the bijectivity of $f_{e}$ and the identity in \eqref{eq Propo ky identity} show that $x\in \ker\left(\varphi_e\right)$ if and only if $\Delta (x)\in  \ker \left(\varphi_{r(\Delta(e))} \right).$
\end{proof}

Let $e$ be a minimal tripotent in a JB$^*$-triple $E$. It follows from the weak$^*$-density of $E$ inside $E^{**}$ and the separate weak$^*$-continuity of the triple product of $E^{**}$ that $e$ is a minimal tripotent in $E^{**}$. Therefore $e$ lies in the atomic part of $E^{**}$. Therefore, there exists a unique pure atom $\varphi_e \in \partial_{e}(B_{E^*})$ satisfying $\varphi_e (e)=1$ \cite[Proposition 4]{FriRu_structure_1985}. According to \cite{Pe2023RIMS,Peralta2023ResultsMath} given two minimal tripotents $e,v$ in $E$ the \emph{triple transition pseudo-probability} from $v$ to $e$ is defined as the complex number $\varphi_e(v)$. It is known that the triple transition pseudo-probability
is symmetric, that is, $\varphi_e (v) = \overline{\varphi_v (e)}$ for every pair of minimal tripotents $e,v$ in $E$ (see \cite[Lemma 2.2]{FriRu_structure_1985} or \cite[$(2.3)$]{Pe2023RIMS}).

\begin{proposition}\label{prop:linear-comb-minimal} Let $e_0, e_1, \dots, e_m$ be a family of minimal tripotents in a JB$^*$-triple $E$, and let $\varphi_{e_0},\varphi_{e_1},\ldots, \varphi_{e_m}$ denote the pure atoms in $\partial_{e}(B_{E^*})$ supported at the minimal tripotents $e_0, e_1, \dots, e_m$, respectively. Then for every finite family of complex numbers $\alpha_0, \alpha_1, \dots, \alpha_m$ we have $$
	\sum_{i=0}^m \alpha_i e_i = 0 \hbox{ if and only if } \sum_{i=0}^m \overline{\alpha_i} \varphi_{e_i} = 0.$$
	
	\noindent Consequently, $e_0\in \hbox{span}\{e_1,\ldots, e_m\}$ if and only if $\varphi_{e_0}\in \hbox{span}\{\varphi_{e_1},\ldots, \varphi_{e_m}\}$.	
\end{proposition}

\begin{proof} Suppose first that $\displaystyle \sum_{i=0}^m \alpha_i e_i = 0$. Let $\mathcal{A}$ denote the atomic part of $E^{**}$ (i.e. the weak$^*$-closed ideal of $E^{**}$ generated by all its minimal tripotents). It is known that each $\varphi\in \partial_{e}(B_{E^*})$ satisfies $\varphi = \varphi P_{\mathcal{A}}$, where $P_{\mathcal{A}}$ stands for the canonical projection of $E^{**}$ onto $\mathcal{A}$ \cite[Theorems 1 and 2]{FriRu_structure_1985}. Given a minimal tripotent $w\in \mathcal{A}\subseteq E^{**}$ we have
	$$\left(\sum_{i=0}^m \overline{\alpha_i} \varphi_{e_i}\right)(w) = \sum_{i=0}^m \overline{\alpha_i} \varphi_{e_i}(w) = \sum_{i=0}^m \overline{\alpha_i} \overline{\varphi_{w}(e_i)} = \overline{\varphi_w\left(\sum_{i=0}^m \alpha_i e_i\right)} = \varphi_w(0) = 0.$$
	Since the functional $\displaystyle \sum_{i=0}^m \overline{\alpha_i} \varphi_{e_i}$ is weak$^*$-continuous, it must vanish on $\mathcal{A}$. Finally, $$\displaystyle 0= \left(\sum_{i=0}^m \overline{\alpha_i} \varphi_{e_i}\right) P_{\mathcal{A}} = \sum_{i=0}^m \overline{\alpha_i} \left(\varphi_{e_i} P_{\mathcal{A}} \right) = \sum_{i=0}^m \overline{\alpha_i} \varphi_{e_i}.$$
	
	Conversely, suppose that $\displaystyle \sum_{i=0}^m \overline{\alpha_i} \varphi_{e_i} \equiv 0$ in $E^*$. Then, for every $\varphi_w \in \partial_e({B}_{E^*})$ supported at a minimal tripotent $w\in E^{**},$ we get $$
	\varphi_w\left(\sum_{i=0}^m \alpha_i e_i\right) = \sum_{i=0}^m \alpha_i \varphi_w(e_i) = \overline{\left(\sum_{i=0}^m \overline{\alpha_i} \varphi_{e_i}\right)(w)} = 0.$$
	Finally, since the elements in $\partial_e({B}_{E^*})$ separate the points in $E$, we deduce that $\displaystyle \sum_{i=0}^m \alpha_i e_i =0.$ 
\end{proof}

A combination of Propositions \ref{prop key identity fe and vaphie} and  \ref{prop:linear-comb-minimal} with Corollary~\ref{c existence of the bijection fe} leads us to the following stronger conclusion. 

\begin{proposition}\label{prop 9 liner dependence images under Delta} Let $\Delta : E \to F$ be a surjective mapping preserving truncations in both directions between two atomic JBW$^*$-triples. Let $\varphi_{e_0},\varphi_{e_1},\ldots, \varphi_{e_m}$ be pure atoms in $\partial_{e}(B_{E^*})$ supported at minimal tripotents $e_0, e_1, \dots, e_m$ in $E$. Then, the following statements are equivalent:
	\begin{enumerate}[$(a)$]
		\item $e_0\in \hbox{span}\{e_1,\ldots, e_m\}$. 
		\item $\varphi_{e_0}\in \hbox{span}\{\varphi_{e_1},\ldots, \varphi_{e_m}\}$.
		\item $\varphi_{r\left(\Delta(e_0)\right)}\in \hbox{span}\{\varphi_{r\left(\Delta(e_1)\right)},\ldots, \varphi_{r\left(\Delta(e_m)\right)}\}$.
		\item $r\left(\Delta(e_0)\right)\in \hbox{span} \{r\left(\Delta(e_1)\right),\ldots,r\left(\Delta(e_m)\right)\}.$
	\end{enumerate}	
	Consequently, the set $\{\varphi_{e_1},\ldots, \varphi_{e_m}\}$ is linearly independent if and only if the set $\{\varphi_{r\left(\Delta(e_1)\right)},\ldots, \varphi_{r\left(\Delta(e_m)\right)}\}$ is. 
\end{proposition}

\begin{proof} We observe that $\Delta$ is actually bijective (cf. Corollary~\ref{c injectivity is automtic for preserevers of trunc in both directions}). \smallskip
	
	The equivalences $(a)\Leftrightarrow (b)$ and $(c)\Leftrightarrow (d)$ follow from Proposition~\ref{prop:linear-comb-minimal}.\smallskip
	
	$(b)\Leftrightarrow (c)$ Fix an arbitrary $i \in \{0,1,\ldots,m\}$. Proposition~\ref{prop key identity fe and vaphie} assures that 
	$$\ker \left( \varphi_{r\left(\Delta(e_i)\right)} \right)  = \Delta \Big(\ker \left( \varphi_{e_i} \right) \Big).$$ We therefore have $$\displaystyle y\in \bigcap_{i=1}^m \ker \left( \varphi_{r\left(\Delta(e_i)\right)} \right) \hbox{ if and only if } x = \Delta^{-1} (y)\in \bigcap_{i=1}^{m} \ker \left( \varphi_{e_i} \right),$$ and $$\displaystyle y\in \ker \left( \varphi_{r\left(\Delta(e_0)\right)} \right) \hbox{ if and only if } x = \Delta^{-1} (y)\in \ker \left( \varphi_{e_0} \right).$$ Finally, $\varphi_{r\left(\Delta(e_0)\right)}\in \hbox{span}\{\varphi_{r\left(\Delta(e_1)\right)},\ldots, \varphi_{r\left(\Delta(e_m)\right)}\}$ if and only if $\bigcap_{i=1}^{m} \ker \left( \varphi_{r\left(\Delta(e_i)\right)} \right)\subseteq \ker\left( \varphi_{r\left(\Delta(e_0)\right)} \right)$ if and only if $\bigcap_{i=1}^{m} \ker \left( \varphi_{e_i} \right)\subseteq \ker\left( \varphi_{e_0} \right)$ if and only if $\varphi_{e_0}$ is a linear combination of $\varphi_{e_1},\ldots, \varphi_{e_m}$.
\end{proof}

In a Cartan factor with dimension $\geq 2$ every minimal tripotent can be written as a finite linear combination of at least another two or three linearly independent minimal tripotents.  

\begin{lemma}\label{l existence of linear combinations with nonzero coef}
	Let $v$ be a minimal tripotent in a Cartan factor $C$ with  dim$(C)\geq 2$. Then there exist $m \in \{2,3\}$, linearly independent minimal tripotents $e_1, \dots, e_m$ in $C$, and non-zero complex numbers $\alpha_1,\ldots, \alpha_m$ such that $\displaystyle 
	v = \sum_{i=1}^m \alpha_i e_i.$
\end{lemma}	

\begin{proof} It is known that $C$ has rank-one precisely when it is isometrically isomorphic to a complex Hilbert space regarded as a type 1 Cartan factor (see the discussion in \cite[\S 3]{BeLoPeRo2004}, \cite[page 210]{Kaup_real_1997}, or \cite[Corollary in page 308]{Dang_classification_1987}). In such a case, $v$ is a norm-one element in the Hilbert space. Since dim$(C)\geq 2,$ there exists another norm-one element $w\in C$ which is a minimal tripotent too and is orthogonal in the Euclidean sense to $v$. Note that $e_1 = \frac{v+ w}{\sqrt{2}}$ and $e_2 = \frac{v- w}{\sqrt{2}}$ are two minimal tripotents in $C$ and $v = \frac{1}{\sqrt{2}} e_1 + \frac{1}{\sqrt{2}} e_2$.\smallskip
	
	We assume now that $C$ has rank $\geq 2$. By \cite[Lemma 3.10]{FerPe_low_2018} we can find a minimal tripotent $v_2$ and a rank-$2$ tripotent $u$ in $C$ such that $(v,u,v_2)$ is a trangle in $C$. It is known that the elements $e_1 = \frac{v+u+v_2}{2},$ $e_2 = \frac{v-u+v_2}{2},$ and $e_3 = \frac{v+ i u - v_2}{2}$ are minimal tripotents in $C$ (see, for example, \cite[\S 3]{FerPe_low_2018} or \cite[Lemma 4.3]{LiLiuPe_minimal_2025}), and clearly $$v = \frac{1-i}{2} e_1 + \frac{1+i}{2} e_2 + e_3.$$	
\end{proof}

We are now in a position to prove that, under the hypotheses of Corollary~\ref{c existence of the bijection fe}, for each minimal tripotent $e\in E$, the bijection $f_e:\mathbb{C}\to \mathbb{C}$ given by this result is additive. 

\begin{proposition}\label{p fe is additive}  Let $\Delta : E \to F$ be a surjective mapping preserving truncations in both directions between two atomic JBW$^*$-triples. Suppose, additionally, that $E$ contains no one-dimensional Cartan factors as direct summands.	Then for each minimal tripotent $e$ in $E$, the bijection $f_e:\mathbb{C}\to \mathbb{C}$ given by Corollary~\ref{c existence of the bijection fe} is additive.
\end{proposition}

\begin{proof} Let us fix a minimal tripotent $e\in E$. By Lemma~\ref{l existence of linear combinations with nonzero coef} there exist linearly independent minimal tripotents $e_1,\ldots,e_m$ and non-zero complex numbers $\alpha_1,\ldots, \alpha_m$ such that $\displaystyle 
	e = \sum_{i=1}^m \alpha_i e_i,$ with $m\in\{2,3\}$. A combination of Propositions \ref{prop:linear-comb-minimal} and \ref{prop 9 liner dependence images under Delta} implies that $\displaystyle 
	\varphi_e = \sum_{i=1}^m \overline{\alpha_i} \varphi_{e_i},$ the sets $\{\varphi_{e_1},\ldots, \varphi_{e_m}\}$ and  $\{\varphi_{r\left(\Delta(e_1)\right)},\ldots, \varphi_{r\left(\Delta(e_m)\right)}\}$ are linearly independent, and there exist non-zero complex numbers $\beta_1,\ldots, \beta_m$ such that $\displaystyle 
	\varphi_{r\left(\Delta(e)\right)} = \sum_{i=1}^m {\beta_i} \varphi_{r\left(\Delta(e_i)\right)}.$ \smallskip
	
	By Proposition~\ref{prop key identity fe and vaphie} we have \begin{equation}\label{equation key in linearity of f_e with linear combinations} f_e\left( \sum_{i=1}^m \overline{\alpha_i} \varphi_{e_i} (x)  \right)= f_e\left(\varphi_e (x) \right) = \varphi_{r(\Delta(e))} \left(\Delta(x)\right) = \sum_{i=1}^m {\beta_i} \varphi_{r\left(\Delta(e_i)\right)} \left(\Delta(x)\right),
	\end{equation}	for all $x\in E.$\smallskip
	
	\noindent\emph{Claim 1: For each $1\leq i\leq m$ we have $f_{e} (\overline{\alpha_i} \lambda) = \beta_i f_{e_i} (\lambda),$ for all $\lambda\in \mathbb{C}$.}\smallskip
	
	To prove the claim fix $i_0\in \{1,\ldots,m\}$. By the linear independence of the functionals $\varphi_{e_1},\ldots, \varphi_{e_m},$ we can find vectors $x_1,\ldots, x_m$ in $E$ such that $\varphi_{e_i} (x_k) = \delta_{i,k}$ for all $i,k\in \{1,\ldots, m\}$. It also follows from the identity in Proposition~\ref{prop key identity fe and vaphie} that $\varphi_{r\left(\Delta(e_i)\right)} \left(\Delta(x_k)\right) =0$ for all $i\neq k\in \{1,\ldots, m\}$. By replacing $x$ with $\lambda x_{i_0}$ ($\lambda\in \mathbb{C}$) in \eqref{equation key in linearity of f_e with linear combinations} we arrive at $$\begin{aligned}
		f_e\left(\overline{\alpha_{i_0}} \lambda  \right)&= f_e\left( \sum_{i=1}^m \overline{\alpha_i} \varphi_{e_i} (\lambda x_{i_0})  \right)= \sum_{i=1}^m {\beta_i} \varphi_{r\left(\Delta(e_i)\right)} \left(\Delta(\lambda x_{i_0})\right)  \\&= {\beta_{i_0}} \varphi_{r\left(\Delta(e_{i_0})\right)} \left(\Delta(\lambda x_{i_0})\right)= {\beta_{i_0}} f_{e_{i_0}} \left(\varphi_{e_{i_0}} (\lambda x_{i_0})\right) = {\beta_{i_0}} f_{e_{i_0}} \left(\lambda\right),	
	\end{aligned}$$ for all $\lambda\in \mathbb{C}$. This finishes the proof of Claim 1.\smallskip
	
	Take now two complex numbers $\lambda,\mu$. Since $m\geq 2$, we can now replace $x$ with $\lambda (\overline{\alpha_1})^{-1} x_1 + \mu (\overline{\alpha_2})^{-1} x_2$ in \eqref{equation key in linearity of f_e with linear combinations} to obtain, via \emph{Claim 1} and Proposition~\ref{prop key identity fe and vaphie}, the following identity: $$\begin{aligned}
		f_e \left(\lambda + \mu\right) &= f_e\left( \sum_{i=1}^m \overline{\alpha_i} \varphi_{e_i} (\lambda (\overline{\alpha_1})^{-1} x_1 + \mu (\overline{\alpha_2})^{-1} x_2)  \right) \\ &= \sum_{i=1}^m {\beta_i} \varphi_{r\left(\Delta(e_i)\right)} \left(\Delta\left(\lambda (\overline{\alpha_1})^{-1} x_1 + \mu (\overline{\alpha_2})^{-1} x_2\right)\right) \\
		&=  \sum_{i=1}^m {\beta_i} f_{e_i} \left( \varphi_{e_i} \left( \lambda (\overline{\alpha_1})^{-1} x_1 + \mu (\overline{\alpha_2})^{-1} x_2 \right) \right) \\
		&= {\beta_1}f_{e_1} \left( \varphi_{e_1} \left(\lambda (\overline{\alpha_1})^{-1} x_1 \right) \right) + {\beta_2}f_{e_2} \left( \varphi_{e_2} \left( \mu (\overline{\alpha_2})^{-1} x_2 \right) \right) \\
		&= {\beta_1} f_{e_1} \left(\lambda (\overline{\alpha_1})^{-1}  \right) + {\beta_2}f_{e_2} \left( \mu (\overline{\alpha_2})^{-1} \right) \\
		&= f_e (\overline{\alpha_1} \lambda (\overline{\alpha_1})^{-1}) +f_e (\overline{\alpha_2} \mu (\overline{\alpha_2})^{-1} )= f_e (\lambda) +f_e (\mu).
	\end{aligned}$$  
\end{proof}

Our next goal is to show that the bijections $f_e$ given by Corollary~\ref{c existence of the bijection fe} are all real linear. We establish first a couple of technical lemmas.  

\begin{lemma}\label{l: squared moduli} Let $\Delta : E \to F$ be a surjective mapping preserving truncations in both directions between two atomic JBW$^*$-triples. Suppose, additionally, that $E$ contains no one-dimensional Cartan factors as direct summands. Let $e,v$ be minimal tripotents in $E$, and let $f_e,f_v$ the bijections on $\mathbb{C}$ given by Corollary~\ref{c existence of the bijection fe}. Then, the identity 
$$f_e\left(|\varphi_e(v)|^2 \mu\right)= \left|\varphi_{r(\Delta(e))}(r(\Delta(v)))\right|^2 f_e(\mu)$$ holds for all $\mu\in\mathbb{C}.$ 
\end{lemma}

\begin{proof} By the properties of $f_v$ we have $\Delta(\lambda v)=f_v(\lambda) r(\Delta(v)).$ Apply now $\varphi_{r(\Delta(e))}$ and Proposition~\ref{prop key identity fe and vaphie} to deduce that \begin{equation}\label{eq:A}\begin{aligned}
 f_v(\lambda) \varphi_{r(\Delta(e))} \left( r(\Delta(v)) \right)  &=  \varphi_{r(\Delta(e))} \left( f_v(\lambda) r(\Delta(v)) \right)= \varphi_{r(\Delta(e))}\left(\Delta(\lambda v) \right) \\ & = f_e (\varphi_{e} (\lambda v) ) = f_e (\lambda \varphi_{e} ( v) ) \qquad(\lambda\in\mathbb{C}).
	\end{aligned} \end{equation}
Exchanging $e$ and $v$ and having in mind that $\varphi_v(e)=\overline{\varphi_e(v)}$ and $\varphi_{r(\Delta(v))}(r(\Delta(e)))=\overline{\varphi_{r(\Delta(e))} \left(r(\Delta(v))\right)} $ we get \begin{equation}\label{eq:B}
 f_e (\mu)\,  \overline{\varphi_{r(\Delta(e))} \left( r(\Delta(v))  \right)} =  f_e (\mu) \varphi_{r(\Delta(v))} \left( r(\Delta(e)) \right) = f_v (\mu \varphi_{v} (e)) = f_v (\mu \overline{\varphi_{e} (v)}),\end{equation} for all $\mu\in\mathbb{C}$.\smallskip

Now, taking $\lambda=\mu\overline{\varphi_e (v)}$ in \eqref{eq:A} and using \eqref{eq:B} we arrive at $$f_e(|\varphi_e (v)|^2 \mu)=f_v(\mu \overline{\varphi_e (v)}) \varphi_{r(\Delta(e))} \left( r(\Delta(v)) \right) =|\varphi_{r(\Delta(e))} \left( r(\Delta(v)) \right)|^2 f_e(\mu)\ \ (\mu\in\mathbb{C}).$$
\end{proof}

Our next lemma shows that, in an atomic JBW$^*$-triple containing no one-dimensional Cartan factors as direct summands, the triple transition pseudo-probabilities from a fixed minimal tripotent fill the closed unit disc $\overline{\mathbb{D}}$ of $\mathbb{C}$

\begin{lemma}\label{l: TTP fill the closed disc} Let $E$ be an atomic JBW$^*$-triple containing no one-dimensional Cartan factors as direct summands. Then, for each minimal tripotent $e\in E$, the set $\{\varphi_e(v) : v\in\mathcal{U}_{\min}(E)\}$ of all triple transition pseudo-probabilities from $e$ to other minimal tripotents is the closed unit disc of $\mathbb{C}$.  
\end{lemma}

\begin{proof} Since $e$ is minimal, there exists a  Cartan factor $C$ with $\dim C\ge 2$, which is a direct $\ell_{\infty}$-summand of $E$ and contains $e$. If $C$ has rank one, it is a Hilbert space, the minimal tripotents $C$ are the norm-one vectors $v\in C$ and $\varphi_e(v)=\langle v|e\rangle$, which fills $\overline{\mathbb{D}}$ (the inclusion $\{\varphi_e(v) : v\in\mathcal{U}_{\min}(E)\}\subseteq \overline{\mathbb{D}}$ holds because $\|\varphi_e\|=1$). \smallskip
	
Suppose now that $C$ has rank $\geq 2$. Then $C_0(e)\ne\{0\}$ is an atomic JBW$^*$-triple and an inner ideal of $C$, so it contains a minimal tripotent $w$, which is minimal in $C$ (see \cite[Lemma 3.3]{CabMarPe_daugavet_2024}). Since $C$ is a factor, Lemma 3.6 in \cite{KalPe_extension_2021} (cf. \cite[Lemma 3.10]{FerPe_low_2018}) proves that $C_2(e+w)$ is a spin factor of dimension $\ge 3$. Let $x\mapsto \overline{x}$ denote the involution associated with the spin factor structure of $C_2(e+w)$. Choose euclidean orthonormal elements $a,b,c$ in the Hilbert spaces associated with the spin factor $C_2(e+w)$ such that $a= \overline{a},b= \overline{b},c=\overline{c},$ and $e=\tfrac12(a+ib)$. For each real number $\theta$, the element  $v_\theta=\frac{\cos(\theta)\, a+\sin(\theta)\, c+ib}{2}$ is a minimal tripotent in $C_2(e+w),$ and hence minimal in $C$ and in $E$ (see \cite[Lemma 3.3]{CabMarPe_daugavet_2024}). It is not hard to check that $P_2(e)(v_\theta)=Q(e) Q(e) (v_\theta) = Q(e) \left( \frac{1+\cos\theta}{2}\,e \right) =  \frac{1+\cos\theta}{2}\,e$. Thus $\varphi_e(v_\theta)=\frac{1+\cos\theta}{2},$ and $\varphi_e(\mu\, v_\theta)=\mu\, \frac{1+\cos\theta}{2},$ for all $\theta\in \mathbb{R}$, $\mu\in \mathbb{C}$ with $|\mu| =1$. This proves that $\{\varphi_e(v) : v\in\mathcal{U}_{\min}(E)\}\supseteq\overline{\mathbb{D}}$, and the reverse inclusion is clear.
\end{proof}

We are now in a position to prove that the bijections $f_e$ given by Corollary~\ref{c existence of the bijection fe} are real linear. 

\begin{lemma}\label{l:fe is real-linear} Let $\Delta : E \to F$ be a surjective mapping preserving truncations in both directions between two atomic JBW$^*$-triples. Suppose, additionally, that $E$ contains no one-dimensional Cartan factors as direct summands. Then for each minimal tripotent $e$ in $E$, the bijection $f_e:\mathbb{C}\to \mathbb{C}$ given by Corollary~\ref{c existence of the bijection fe} is real linear.
\end{lemma}

\begin{proof}
By Lemma~\ref{l: squared moduli}, for each minimal tripotent $v$ in $E$ we have $$f_e\left(|\varphi_e(v)|^2 \mu\right)= \left|\varphi_{r(\Delta(e))}(r(\Delta(v)))\right|^2 f_e(\mu), \hbox{ for all } \mu \in \mathbb{C}.$$ This proves, via Lemma~\ref{l: TTP fill the closed disc}, that for each $t\in  \{|\varphi_e(v)|^2: v\in\mathcal{U}_{\min}(E)\}=[0,1]$ there exists a unique $c(t)= \frac{f_e\left(|\varphi_e(v)|^2 \right)}{f_e(1)}\ge 0$ with
	$f_e(t\mu)=c(t)f_e(\mu)$ for all $\mu\in \mathbb{C}$.\smallskip 
	
Let $S=\{t\in\mathbb{R}: \exists \delta(t)\in\mathbb{R},\ f_e(t\mu)=\delta(t) f_e(\mu)\ \forall\mu\in \mathbb{C}\}$. Note that for each $t\in S$, the real number $\delta(t)$ is unique. By additivity of $f_e$ (Proposition~\ref{p fe is additive}), $S$ is closed under sums and differences and $\delta: S\to \mathbb{R}$ is additive.
By the conclusion in the first part of this proof $S\supseteq [0,1]$, hence $S=\mathbb{R}$, and $\delta(t)= c(t)\ge 0$ for all $t\in[0,1]$. An additive function bounded below on an interval is linear, so $\delta(t)=\delta(1) t = t$ (as  $f_e(1\cdot\mu)=f_e(\mu)$).
	Therefore $f_e(t\mu)=tf_e(\mu)$ for all real $t$.
\end{proof}

We continue with a series of three technical lemmas. 

\begin{lemma}\label{l:modulus} Let $\Delta : E \to F$ be a surjective mapping preserving truncations in both directions between two atomic JBW$^*$-triples. Suppose, additionally, that $E$ contains no one-dimensional Cartan factors as direct summands. Then, for each pair of minimal tripotents $e,v\in E$, we have $\big|\varphi_{r(\Delta(e))}\big(r(\Delta(v))\big)\big| = |\varphi_e(v)|$.
\end{lemma}

\begin{proof}
By Lemmas~\ref{l:fe is real-linear} and~\ref{l: squared moduli}, $|\varphi_e(v)|^2f_e(1)=f_e\big(|\varphi_e(v)|^2\big)=\big|\varphi_{r(\Delta(e))}(r(\Delta(v)))\big|^2f_e(1)$. The desired equality follows from the fact that  $f_e(1)=\|\Delta(e)\|>0$ (cf. Corollary~\ref{c existence of the bijection fe}).
\end{proof}

\begin{lemma}\label{l:same-f} Let $\Delta : E \to F$ be a surjective mapping preserving truncations in both directions between two atomic JBW$^*$-triples. Suppose, additionally, that $E$ contains no one-dimensional Cartan factors as direct summands. Assume that $e,v$ are minimal tripotents in $E$ with $\varphi_e(v)>0$. Then $f_v=f_e$, where $f_e,f_v:\mathbb{C}\to \mathbb{C}$ are the bijections given by Corollary~\ref{c existence of the bijection fe} for $e$ and $v$, respectively.
\end{lemma}

\begin{proof} Observe that $f_e$ and $f_v$ are real linear by Lemma~\ref{l:fe is real-linear}. By applying the identity  \eqref{eq:A} in the proof of Lemma~\ref{l: squared moduli} we get 
	$\varphi_e(v)\,f_e(\lambda)=f_e\big(\lambda\varphi_e(v)\big)=f_v(\lambda)\,\varphi_{r(\Delta(e))}\big(r(\Delta(v))\big)$.
	By Lemma~\ref{l:modulus}, $\big|\varphi_{r(\Delta(e))}(r(\Delta(v)))\big|=\varphi_e(v)>0$, so
	$f_v=\omega f_e$ with $\omega=\varphi_e(v)\big/\varphi_{r(\Delta(e))}\big(r(\Delta(v))\big)\in\mathbb T$.
	At $\lambda=1$ both $f_v(1)$ and $f_e(1)$ are positive, so $\omega=1$.
\end{proof}

\begin{lemma}\label{l:chain}
Let $E$ be an atomic JBW$^*$-triple containing no one-dimensional Cartan factors as direct summands. Then, for every $e\in\mathcal{U}_{min}(E)$ there exist $v,w\in\mathcal{U}_{min}(E)$ with $\varphi_e(v)>0$, $\varphi_v(w)>0$ and $\varphi_e(w)\notin\mathbb R$.
\end{lemma}

\begin{proof} As in the proof of Lemma~\ref{l: TTP fill the closed disc}, the minimality of $e$ implies the existence of a Cartan factor $C$ with $\dim C\ge 2$, which is a direct $\ell_{\infty}$-summand of $E$ and contains $e$. If $C$ is a Hilbert space, take a norm-one vector $u\in C$ with $\langle u |  e\rangle =0$, and set  $v=\tfrac1{\sqrt2}(e+u)$ and $w=i\,\frac{\cos(\theta)}{\sqrt2}\,e+ \left(\sin(\theta)- i\,\frac{\cos(\theta)}{\sqrt2}\right) u$. Then $\|w\|=1$, $\varphi_{e} (v) = \langle v|e\rangle=1/\sqrt2>0$, $\varphi_{v}(w)=\langle w|v\rangle= \frac{i \cos(\theta)}{{2}} + \frac{\sin(\theta)}{\sqrt{2}} - \frac{i \cos(\theta)}{{2}} = \frac{\sin(\theta)}{\sqrt{2}}>0$, and $\varphi_{e} (w)=\langle w|e\rangle=i\,\frac{\cos(\theta)}{\sqrt2}\notin\mathbb R$, for all $\theta \in (0,\frac{\pi}{2})$.\smallskip

If $\operatorname{rank}C\ge2$, arguing as in the proof of Lemma~\ref{l: TTP fill the closed disc} we deduce the existence of a minimal tripotent $w_0\in C,$ which is orthogonal to $e$, and three norm-one elements $a = \overline{a}, b= \overline{b}, c= \overline{c}$ in the spin factor $C_2(e+w_0),$ which are mutually orthogonal with respect to the inner product, such that  $e=\frac12(a+ib).$ In particular,  $\overline{e}=\frac12(a- i b).$ Define $v= \frac{a+ i c}{2}$, and $$w_{\alpha} =\operatorname{Re}(\alpha) a - \operatorname{Im}(\alpha) b +  \frac{1}{2} i c = \frac{2(\operatorname{Re}(\alpha) a - \operatorname{Im}(\alpha) b) + i c }{2} = \alpha e +\overline{\alpha}\, \overline{e} + i\frac{1}{2} c,$$ where $\alpha\in\mathbb C\setminus \mathbb{R}$ satisfies $\operatorname{Re}(\alpha)>0$ and $|\alpha|=\frac12$.\smallskip 

It is not hard to check, using the spin factor structure, that $v$ and $w_\alpha$ are minimal tripotents in $C_2(e+w_0)$, and $C$. Alternatively, one can observe that $(e,ic,\overline e)$ is a trangle and apply \cite[Lemma 4.3(b)]{LiLiuPe_minimal_2025}.\smallskip 

Furthermore, by definition, $\varphi_e (v) = 2 \langle v| e\rangle = \frac12,$  $\varphi_e (w_{\alpha}) = 2 \langle w_{\alpha}| e\rangle = \alpha\notin\mathbb{R},$  and $\varphi_v (w_{\alpha}) = 2 \langle w_{\alpha}| v\rangle = \operatorname{Re}(\alpha)+\frac12>0.$
\end{proof}

Our conclusions on the bijections $f_e$ provided by Corollary~\ref{c existence of the bijection fe} now show that these maps are linear or conjugate-linear.

\begin{proposition}\label{p:linear} Let $\Delta : E \to F$ be a surjective mapping preserving truncations in both directions between two atomic JBW$^*$-triples. Suppose, additionally, that $E$ contains no one-dimensional Cartan factors as direct summands. Then, for each $e\in\mathcal{U}_{\min}(E)$, one of the following statements holds:
	\begin{enumerate}[$(a)$]
		\item $f_e(\mu)=f_e(1)\,\mu$ for all $\mu\in\mathbb C$;
		\item $f_e(\mu)=f_e(1)\,\overline{\mu}$ for all $\mu\in\mathbb C$,
	\end{enumerate}
	where $f_e:\mathbb{C}\to \mathbb{C}$ is the bijection given by Corollary~\ref{c existence of the bijection fe}.
\end{proposition}

\begin{proof} Take $v,w$ as in Lemma~\ref{l:chain}. Lemma~\ref{l:same-f} applied to $(e,v)$ and $(v,w)$ gives $f_e=f_v=f_w$.
	By \eqref{eq:A} applied to the pair $(e,w)$, with $\varphi_e(w)\notin\mathbb R$,
	$$
	f_e\big(\lambda\,\varphi_e(w)\big)=\varphi_{r(\Delta(e))}\big(r(\Delta(w))\big)\,f_e(\lambda)\qquad(\lambda\in\mathbb C).$$
	Since $f_e$ is $\mathbb R$-linear (Lemma~\ref{l:fe is real-linear}), $f_e(\mu)=\alpha\mu+\beta\bar\mu$ for some $\alpha,\beta\in\mathbb C$. Comparing the coefficients of $\lambda$ and $\bar\lambda$ gives
	$$
	\alpha\Big(\varphi_e(w)-\varphi_{r(\Delta(e))}\big(r(\Delta(w))\big)\Big)=0,\qquad
	\beta\Big(\overline{\varphi_e(w)}-\varphi_{r(\Delta(e))}\big(r(\Delta(w))\big)\Big)=0 .
	$$
	If $\alpha\neq0\neq\beta$, then $\varphi_e(w)=\varphi_{r(\Delta(e))}(r(\Delta(w)))=\overline{\varphi_e(w)}$, so $\varphi_e(w)\in\mathbb R$, a contradiction. As $f_e\ne0$, exactly one of $\alpha,\beta$ vanishes, and $f_e(1)>0$ gives the value of the other.
\end{proof}

In the next result, we prove that for any surjective map between two atomic JBW$^*$-triples preserving truncations in both directions, every minimal tripotent in the codomain arises as the range tripotent of the image of some minimal tripotent in the domain. 

\begin{proposition}\label{p ranges of Delta of minimal fill all minimal in codomain}
Let $\Delta : E \to F$ be a surjective mapping preserving truncations in both directions between two atomic JBW$^*$-triples. Suppose, additionally, that $E$ contains no one-dimensional Cartan factors as direct summands. Then $\mathcal{U}_{min}(F)=\{r(\Delta(e)):e\in\mathcal{U}_{min}(E)\}$.
\end{proposition}

\begin{proof} For each  $e\in\mathcal{U}_{min}(E)$, Lemma~\ref{l first properties of surjections preserving truncations}$(b)$ gives $\Delta(e)=\alpha u$ with $\alpha\neq0$ and $u\in\mathcal{U}_{min}(F)$, so $r(\Delta(e))=\frac{\alpha}{|\alpha|}u\in\mathcal{U}_{min}(F)$. This is the inclusion ``$\supseteq$''.
	Conversely, let $v\in\mathcal{U}_{min}(F)$. By Lemma~\ref{l first properties of surjections preserving truncations}$(b)$ applied to $\Delta^{-1}$ (see also Corollary~\ref{c injectivity is automtic for preserevers of trunc in both directions}), $\Delta^{-1}(v)=\lambda e_0$ with $\lambda\ne0$ and $e_0\in\mathcal{U}_{min}(E)$. By Lemma~\ref{l first properties of surjections preserving truncations}$(c)$, $v\in\mathbb C\,r(\Delta(e_0))$, and since both are norm-one tripotents, $v=\theta\, r(\Delta(e_0))$ with $\theta\in\mathbb T$.
	By Proposition~\ref{p:linear}, $f_{e_0}(\eta)=f_{e_0}(1)\,\eta$ or $f_{e_0}(1)\,\bar\eta$ for $\eta\in\mathbb T$. Choose $\eta=\theta$ in the first case and $\eta=\bar\theta$ in the second. Then $\Delta(\eta e_0)=f_{e_0}(1)\,\theta\, r(\Delta(e_0))$, and therefore
	$r(\Delta(\eta e_0))=\theta\, r(\Delta(e_0))=v$, with $\eta e_0\in\mathcal{U}_{min}(E)$.
\end{proof}

The culminating result of this paper combines the characterisation of linear dependence in terms of truncations from Section~\ref{sec: linear dependence} with the new characterisation of minimal tripotents in terms of the maximality of the set of upper bounds for the relation $\precsim_t$ from Section~\ref{sec: characterisation of minimal tripotents}, deducing that any surjective map preserving truncations in both directions between two atomic JBW$^*$-triples, whose domain contains no one-dimensional Cartan factors as direct summands, is automatically additive.

\begin{theorem}\label{thm automatic additivity of bijective Truncation preserevers} Let $\Delta : E \to F$ be a surjective mapping preserving truncations in both directions between two atomic JBW$^*$-triples. Suppose, additionally, that $E$ contains no one-dimensional Cartan factors as direct summands. Then $\Delta$ is additive.
\end{theorem}

\begin{proof} Fix two arbitrary elements $x,y\in E$. It follows from Proposition~\ref{p ranges of Delta of minimal fill all minimal in codomain} that $\mathcal{U}_{\min}(F) = \left\{ r\left(\Delta (e)\right) : e\in\mathcal{U}_{\min}(E) \right\}$. So, given $v\in \mathcal{U}_{\min} (F)$ there exists $e\in \mathcal{U}_{\min} (E)$ such that $v = r\left(\Delta(e)\right)$. By the identity established in Proposition \(\ref{prop key identity fe and vaphie}\), together with the additivity of $f_e$ (cf. Proposition~\ref{p fe is additive}), we obtain
$$\begin{aligned}
		\varphi_{r(\Delta(e))}(\Delta(x+y))
		&=f_e\bigl(\varphi_e(x+y)\bigr) =f_e\bigl(\varphi_e(x)\bigr)
		+f_e\bigl(\varphi_e(y)\bigr)\\
		&=\varphi_{r(\Delta(e))}(\Delta(x))
		+\varphi_{r(\Delta(e))}(\Delta(y)).
	\end{aligned}
	$$ That is, \begin{equation}\label{equation varphiDelta e vanishs on w}
		\varphi_{v}\left( \Delta(x+y)-\Delta(x)-\Delta(y) \right)= \varphi_{r(\Delta(e))}\left( \Delta(x+y)-\Delta(x)-\Delta(y) \right)=0,
	\end{equation} for all  $v\in\mathcal{U}_{\min}(F)$ (because $v$ was arbitrarily chosen). \smallskip

Finally, since $F$ is atomic, the linear span of its pure atoms is norm dense in $F_*$ (see \cite[Theorem 1]{FriRu_structure_1985}). It then follows that every element in $F_*$ vanishes at $\Delta(x+y)-\Delta(x)-\Delta(y)$. As $F_*$ separates the points of $F$, we conclude that $ \Delta(x+y)-\Delta(x)-\Delta(y)=0,$ and thus $\Delta$ is additive.
\end{proof}

The hypothesis ``$E$ contains no one-dimensional Cartan factors as direct summands'' enters through Lemma~\ref{l existence of linear combinations with nonzero coef} and Proposition~\ref{p fe is additive} (additivity of $f_e$) and through Lemmas~\ref{l: TTP fill the closed disc} and~\ref{l:chain}, where $\dim C\geq 2$ is needed to find the auxiliary minimal tripotents (hence also in Propositions~\ref{p:linear} and~\ref{p ranges of Delta of minimal fill all minimal in codomain}). It is not cosmetic. For example, if $E = F = \mathbb{C}$ we have $a\precsim_t b$ if and only if $a = 0$ or $a = b$, so every bijection $\Delta$ on $\mathbb{C}$ with $\Delta (0)=0$ preserves truncations in both directions and Theorem~\ref{thm automatic additivity of bijective Truncation preserevers} fails.\smallskip 

If we combine the previous theorem with the main conclusion on bijective additive preservers between atomic JBW$^*$-triples in \cite{LiLiuPe_minimal_2025} the conclusion is more complete and deeper. 

\begin{corollary}\label{c automatic real linearity of bijective Truncation preserevers} Let $\Delta : E \to F$ be a surjective mapping preserving truncations in both directions between two atomic JBW$^*$-triples. Suppose, additionally, that $E$ contains no one-dimensional Cartan factors as direct summands. Then $\Delta$ is automatically a real linear isomorphism of Banach spaces, and the JBW$^*$-triples $E$ and $F$ are in fact isometrically isomorphic as real Banach spaces.\smallskip
	
	\noindent Furthermore, suppose $\displaystyle E = \bigoplus_{k\in \Gamma_1}^{\ell_{\infty}} C_k$ and $\displaystyle F = \bigoplus_{{j\in \Gamma_2}}^{\ell_{\infty}} \widetilde{C}_j$,  where $\{C_k\}_{k\in \Gamma_1}$ and $\{\widetilde{C}_j\}_{j\in \Gamma_2}$ are two families of Cartan factors with dim$(C_k)\geq 2$ for all $k$, and let $\Lambda: E\to F$ be a surjective mapping. Then the following statements are equivalent:  
	\begin{enumerate}[$(a)$]
		\item $\Lambda
		$ preserves truncations in both directions. 
		\item There exists a  bijection $\sigma: \Gamma_1\to \Gamma_2$, a positive invertible element  $(\gamma_k)_{k\in \Gamma_1}$ in $\ell_{\infty}(\Gamma_1)$, and a family $(\Phi_k)_{k\in \Gamma_1},$ where each $\Phi_k$ is a (complex) linear or a conjugate-linear (isometric) triple isomorphism from $C_k$ onto $\widetilde{C}_{\sigma(k)}$ satisfying $$\Lambda(x) = \Big( \gamma_{k} \Phi_k \left(\pi_k(x)\right) \Big)_{k\in\Gamma_1},\  \hbox{ for all } x\in E,$$ where $\pi_k$ denotes the canonical projection of $E$ onto $C_k.$  
	\end{enumerate} 
\end{corollary}

In the particular case where $E=F=B(H)$, Corollary~\ref{c automatic real linearity of bijective Truncation preserevers} yields an improved version of \cite[Theorem 3.5]{MaoJi_truncations_2024}.

\begin{corollary}\label{c new Mao Ji}  Let $H$ be a complex Hilbert space with dim$(H)\geq 2$, and let $\Phi : {B}({H}) \to {B}({H})$ be a surjective mapping. Then $\Phi$ preserves truncations of operators in both directions if, and only if, there exist a positive scalar $\alpha$ and operators $u, v$ on ${H}$ which are either both unitary or both anti-unitary such that
	$$\Phi(x) = \alpha u x v, \ \forall x \in {B}({H}), \hbox{ or } \Phi(x) = \alpha u x^* v, \ \forall x \in {B}({H}).$$
\end{corollary}

\medskip\medskip

\subsection*{Acknowledgements} L. Li was supported by National Natural Science Foundation of China (grant No. 12571143). A.M. Peralta has been supported by MICIU/AEI/10.13039/501100011033 and ERDF/EU through the grants PID2021-122126NB-C31 and PID2025-167660NB-I00, by grant FQM-375 funded by Junta de Andaluc{\'i}a, and by the Bureau of Foreign Experts Affairs, MOHRSS, PRC China (grant S20250924). \smallskip

This work was partly carried out during A.M. Peralta's visits to Nankai University and the Chern Institute of Mathematics in June and October 2026, whose hospitality is gratefully acknowledged.

\subsection*{Statements and Declarations} 

All authors declare that they have no conflicts of interest to disclose. \smallskip

\noindent Generative AI (Claude, developed by Anthropic) was used for language editing, grammar checking, and stylistic refinement of the text, and also as an assistant in a pre-submission review and in testing and checking results and arguments. All results and arguments were examined and verified by the authors, who take full responsibility for the entire content of the manuscript.

\subsection*{Author Contributions} All authors contributed equally.

\subsection*{Data availability}

There are no data associated with this submission.

\end{document}